\documentclass[10pt,a4paper]{amsart}

\usepackage{amsmath,amsfonts,amscd,amssymb,amsthm,verbatim}
\usepackage{graphicx,mathrsfs,bbm,mathtools,enumitem}
\usepackage[dvipsnames,table,xcdraw]{xcolor}
\usepackage{thmtools}
\usepackage{caption,subcaption,listings,soul}
\usepackage{tikz,tikz-cd}
\usepackage{colonequals}
\usepackage{algorithmic}
\usepackage{float}

\usepackage[
  left=3cm,right=3cm,top=3.5cm,bottom=3.5cm,
  footskip=1cm,headsep=1.5cm
]{geometry}

\usepackage{hyperref}
\usepackage[alphabetic]{amsrefs}
\usepackage[ruled]{algorithm}
\usepackage{cleveref}

\usepackage{texmac}

\calsymbols{c}{A,B,D,F,G,H,I,K,L,O,P,S,T,U,X,Y,C}
\bbsymbols{}{G,T,F}
\bbsymbols{b}{R,A,S,P}
\fraksymbols{f}{p,m,g,k,P,N,M,n,q,c,A}
\scrsymbols{s}{A,B,K,L,S,T,W,X,Y,k}
\mathbfsymbols{bf}{u,v,w,c,A,x,y,h}
\newcommand{\bk}{\Bbbk}
\operators{PSL,nrd,Ad,vol,disc,free,Ann,ss,MaxSpec,split,ram,SO,SU,sign,AI,PS,O,im,temp,M,id,Jac}
\operators{ind,Cl,Art,gcd,cyc,tors,PR,Ext,N,Pell,nd,an,ur,cts,Frob,inv,res,div,prob,Alt,Map,Br,Li,Inj,Sym,Surj,Mat,Frac}
\DeclareMathOperator{\uH}{H}
\DeclareMathOperator{\Norm}{N}

\newcommand{\idelesmodsquaresset}[2]{\prod_{v\in #2}#1_v^\times/#1_v^{\times 2}}
\NewDocumentCommand\FbL{O{b} O{L}}{\cF^{#1}_{#2}}

\theoremstyle{plain}

\theoremstyle{definition}

\theoremstyle{plain}

\numberwithin{algorithm}{section}

\crefname{equation}{equation}{equations}
\Crefname{equation}{Equation}{Equations}
\crefname{conjecture}{conjecture}{conjectures}
\Crefname{conjecture}{Conjecture}{Conjectures}
\crefname{coro}{corollary}{corollaries}
\Crefname{coro}{Corollary}{Corollaries}
\crefname{corox}{corollary}{corollaries}
\Crefname{corox}{Corollary}{Corollaries}
\crefname{thmx}{theorem}{theorems}
\Crefname{thmx}{Theorem}{Theorems}
\crefname{problem}{problem}{problems}
\Crefname{problem}{Problem}{Problems}

\newcommand{\RR}{\mathbb{R}}
\newcommand{\ZZ}{\mathbb{Z}}
\newcommand{\QQ}{\mathbb{Q}}

\newcommand{\CC}{\mathbb{C}}
\newcommand{\PP}{\mathbb{P}}

\newcommand{\hilb}[2]{Y_{#1}(#2)}
\newcommand{\humb}[2]{\cH_{#1}(#2)}
\newcommand{\hilbirr}[2]{Y_{#1}^{\mathsf{irr}}(#2)}
\newcommand{\humbirr}[2]{\cH_{#1}^{\mathsf{irr}}(#2)}
\newcommand{\hilbwei}[1]{Y_{#1}^{w}}
\newcommand{\humbwei}[1]{\cH_{#1}^{w}}
\newcommand{\charzero}{L}

\definecolor{mylinkcolor}{RGB}{0,0,255}
\definecolor{mycitecolor}{RGB}{169,169,169}
\definecolor{myurlcolor}{RGB}{255,20,147}
\definecolor{mybiburlcolor}{RGB}{80,80,80}

\title{On 2-Selmer distributions for abelian varieties with extra endomorphisms}
\author{Alex Bartel and Adam Morgan}

\begin{document}

\address{School of Mathematics and Statistics, University of Glasgow,
University Place, Glasgow G12 8SQ, United Kingdom}
\email{alex.bartel@glasgow.ac.uk}
 
\address{Gonville and Caius College, University of Cambridge, Trinity Street, Cambridge, CB2 1TA, United Kingdom}
 \email{ ajm269@cam.ac.uk}

 \address{Inria and Laboratoire d'Informatique de l'École polytechnique, CNRS, Institut Polytechnique de Paris, Palaiseau, France}
\email{samuel.frengley@inria.fr}
\urladdr{\url{https://samfrengley.github.io/}}

\maketitle

\vspace{-15pt}
\begin{center}
(with an appendix by Sam Frengley)
\end{center}

\begin{abstract}
We determine the distribution of $2$-Selmer groups in families of quadratic twists of certain abelian varieties over $\Q$ whose endomorphism ring is larger than $\Z$. We allow families that are defined by certain Frobenian conditions. As an application, we give sufficient criteria for generalised Kummer varieties of such abelian varieties to have rational points. In the appendix, explicit birational models for some Hilbert modular surfaces with full level $2$ structure are given, which provide examples in which our hypotheses apply.
\end{abstract}

\section{Introduction}

In \cite{MR2833483} Poonen and Rains model $p$-Selmer groups of elliptic curves, for a prime number $p$, as intersections of random maximal isotropic subspaces in a large quadratic space over $\F_p$. While they do not make conjectures in quadratic twist families, when $p=2$ there are several instances, both of quadratic twist families of elliptic curves and of higher dimensional abelian varieties, in which the distribution of $2$-Selmer groups is known and agrees with that predicted by the Poonen--Rains model (after accounting for the contribution coming from rational $2$-torsion points). See \cite{MR1292115, MR3101079, MR3230846, MR4999533} and the references therein.  

One situation in which one  typically does not expect the Poonen--Rains model to apply is when all abelian varieties in the family have  endomorphism ring larger than $\Z$, since then the relevant Selmer groups carry extra structure.
In \cite{shu2025quadraticspacesselmergroups}, Shu constructs a generalised model in this setting and makes analogous conjectures to those of Poonen--Rains. 
By analogy with the Poonen--Rains heuristic, the conjectured probability distribution arises as the distribution of intersections of maximal isotropic subspaces of suitable quadratic spaces over more general finite fields. In \cite{shu2025quadraticspacesselmergroups2} they prove that this distribution is the limiting distribution in certain $p$-th twist families for $p\geq 3$, as the number of primes dividing the conductor of the twisting character tends to infinity. 

In this paper we prove the analogous conjecture for $2$-Selmer groups in certain quadratic twist families, with respect to the natural ordering. As an application of our results, we prove new instances of the Hasse principle for Kummer varieties associated to abelian varieties with non-trivial endomorphism ring, conditional on finiteness of relevant Shafarevich--Tate groups.  

Let $A/\Q$ be a principally polarised abelian variety with full rational $2$-torsion,
let $g$ be its dimension, let $\Sigma$ be a
finite set of places containing $2$, $\infty$, and all places at which $A$ has bad
reduction. Let $\End A$ denote the ring of endomorphisms of $A$ that are defined over $\Q$. For the rest of the paper, we make the following assumption.
\begin{assumption}\label{ass:k}
The ring  $\cO=\End A$ is an order in a number field and $2$ generates a prime ideal in $\cO$. 
\end{assumption}

Define $k=\cO/2\cO$, noting that $k$ is a field and that we have a natural injection $k\hookrightarrow \End(A[2])$. Let $\dagger$ be the involution on $k$ induced by the Rosati involution on $\End A$.

Since $A$ is assumed to have all its $2$-torsion defined over $\Q$, every element $\sigma$ of the absolute Galois group $G_{\Q}$ defines an endomorphism of $A[2]$ sending $P\in A[2]$ to $\sigma(Q)-Q$, where $Q\in A[4]$ is any
point satisfying $2Q=P$. The resulting map $\gamma\colon G_{\Q}\to \End(A[2])$ is a homomorphism that factors through $\Gal(\Q(A[4])/\Q)$, and for every element of $\End(A)$, the induced endomorphism of $A[2]$  commutes with $\gamma(G_\Q)$.
To state our first result, we introduce the following condition. 

\begin{condition} \label{cond:no_non_triv_subs}
The map $k=\cO/2\cO\to \End A[2]$ is an isomorphism onto the ring of endomorphisms of $A[2]$ that commute with $\gamma(G_{\Q})$.  
  Moreover, the group $A[2]$ has no proper non-trivial subgroups that are invariant under $\gamma(G_\Q)$.\footnote{The assumption that the ring of endomorphisms of $A[2]$ that commute with $\gamma(G_{\Q})$ is a field does not formally imply the second part of Condition \ref{cond:no_non_triv_subs}. For example, if $A$ is an elliptic curve and the image of $\gamma$ consists, with respect to some basis for $A[2]$, of upper triangular $2\times 2$ matrices over $\F_2$, then the ring of endomorphisms that commute with the image is the field $\F_2$ of scalar matrices. However, the subspace spanned by the first basis element is $\gamma(G_{\Q})$-invariant.}
\end{condition}


For all squarefree integers $d$, the $2$-Selmer group $\Sel_2(A_d/\Q)$ of the
quadratic twist of $A$ by $d$ is a $k$-vector space.
Let $q$ be the cardinality of $k$.

For $b\in \idelesmodsquaresset{\Q}{\Sigma}$, let $\FbL[b][]$ be the set of all squarefree
integers $d$ such that $d\equiv b$ in $\idelesmodsquaresset{\Q}{\Sigma}$.
For $X\in \R$, let $\FbL[b][](X)=\{d\in \FbL[b][]: |d|<X\}$. The following is a special case of our main result, Theorem \ref{thm:main_body}.

\begin{theorem}\label{thm:main}
 Assume that Condition \ref{cond:no_non_triv_subs} holds.  Let $b\in \idelesmodsquaresset{\Q}{\Sigma}$. 
  \begin{enumerate}[leftmargin=*,label=\upshape{(\arabic*)}]
    \item\label{item:mainthm_orthog}
      If $\dagger$ is the identity, then there exists $m_b\in \{0,1\}$
      such that for all $d\in \FbL[b][]$ one has $\dim_k\Sel_2(A_d/\Q)\equiv m_b\pmod 2$,
      and for all $r\in \Z_{\geq 0}$ one has
      $$
        \lim_{X\to \infty}\frac{\#\{d\in \FbL[b][](X): \dim_k\Sel_2(A_d/\Q)=\tfrac{2g}{[k:\F_2]}+m_b +2r\}}{\#\FbL[b][](X)}
        = \prod_{j=1}^\infty(1+q^{-j})^{-1}\prod_{j=1}^{m_b+2r}\frac{q}{q^j-1}.
      $$
    \item\label{item:mainthm_unitary}
      If $\dagger$ is not the identity, then for all $r\in \Z_{\geq 0}$ one has 
      $$\lim_{X\to \infty}\frac{\#\{d\in \mathcal{F}^b(X): \dim_k\Sel_2(A_d/\Q)=\tfrac{2g}{[k:\F_2]}+r\}}{\#\FbL[b][](X)} =
        \prod_{j=0}^\infty(1+q^{-j-\tfrac12})^{-1}\prod_{j=1}^{r}\frac{q^{\tfrac12}}{q^j-1}.
      $$
    \end{enumerate}
\end{theorem}

Note that in case \ref{item:mainthm_orthog} the parity of $\dim_k\Sel_2(A_d/\Q)$ is constant as $d$ varies over $\FbL[b][]$.
In Theorem \ref{thm:main_body} we will prove a more general result in which one may,
additionally, impose some Frobenian conditions on $d$, demanding that all prime numbers $p\not\in\Sigma$ dividing
$d$ split completely in some auxiliary Galois number field $L$.

Constant parity of $k$-dimension in case \ref{item:mainthm_orthog} will be shown in
Section \ref{sec:constSelRank} below.
Theorem \ref{thm:main} will then be deduced from the following theorem. Below,
for two $k$-vector spaces $U$, $V$, we denote by $\Inj_k(U,V)$ the set of $k$-linear injections from $U$ to $V$. We denote by $\delta_d\colon A_d(\Q)\to \Sel_2(A_d/\Q)$ the natural map arising from the multiplication-by-$2$ Kummer sequence. Since $A$ has full rational $2$-torsion, the same is true for $A_d$.

\begin{theorem}\label{thm:moments}
  Assume that Condition \ref{cond:no_non_triv_subs} holds. Let $b\in \idelesmodsquaresset{\Q}{\Sigma}$.
  Then for all $r\in \Z_{\geq 0}$, the following assertions hold.
  \begin{enumerate}[leftmargin=*,label=\upshape{(\arabic*)}]
    \item\label{item:moments_orthog} If $\dagger$ is the identity, then we have
      $$
      \lim_{X\to \infty} \frac{1}{\#\FbL[b][](X)}\sum_{d\in \FbL[b][](X)}\#\Inj_k\left(k^r,\frac{\Sel_2(A_d/\Q)}{\delta_d(A_d[2])}\right) = q^{\tfrac{r(r+1)}{2}};
      $$
    \item\label{item:moments_unitary} If $\dagger$ is not the identity, then we have
      $$
      \lim_{X\to \infty} \frac{1}{\#\FbL[b][](X)}\sum_{d\in \FbL[b][](X)}\#\Inj_k\left(k^r,\frac{\Sel_2(A_d/\Q)}{\delta_d(A_d[2])}\right) = q^{\tfrac{r^2}{2}}.
        $$
  \end{enumerate}
\end{theorem}
Again, we will actually prove a more general statement, allowing for Frobenian conditions
on $d$, as in Theorem \ref{thm:moments_body}.
\begin{remark}
In both cases, the $r$-th injection-moment is the number of $r\times r$ matrices over $k$ that are Hermitian with respect to $\dagger$. As our proof will show, this is not a coincidence: these matrices will arise as certain endomorphisms of $A[2]^r$.
\end{remark}

\begin{remark}
Examples of abelian surfaces satisfying Assumption \ref{ass:k} and Condition  \ref{cond:no_non_triv_subs}  are given in Section \ref{sec:examples}.  For instance, let $A$ be the canonically principally polarised Jacobian of the genus $2$ curve 
\[y^2=x(x-1)(x-\tfrac{4}{3})(x-\tfrac{5}{9})(x-\tfrac{7}{12}).\]
 Then $\End(A)$ is the ring $\cO=\Z[\tfrac{1+\sqrt{5}}{2}]$, and  Condition  \ref{cond:no_non_triv_subs} is satisfied with $k=\F_4$ and $\dagger$ trivial. 
 
 On the other hand, if $A$ is the Jacobian of the genus $2$ curve 
 \[y^2=x(x-1)(x-3)(x+\tfrac{1}{2})(x-\tfrac{2}{3})\]
 then  $\End(A)=\Z[\zeta_3]$, and Condition  \ref{cond:no_non_triv_subs} is satisfied with $k=\F_4$ and $\dagger$ non-trivial. 
 \end{remark}

\subsection{Rational points on Kummer varieties} \label{ssec:kummer_vars_points}
Let $\zeta$ be a non-zero class in $H^1(\Q,A[2])=\Hom(\Gal(\bar{\Q}/\Q),A[2])$. Attached to $\zeta$ is a generalised Kummer variety $\sX_\zeta$. There are several works on the existence of rational points on such Kummer varieties \cite{MR2183385,MR3519097,MR3932783,MR4934780,morganskorobogatovhasse,bartelmorgan2025}. All these works use variants of a method of Swinnerton-Dyer, and prove results conditional on finiteness of relevant Shafarevich--Tate groups. In each case, one ultimately deduces the existence of rational points on $\sX_\zeta$ by constructing a suitable quadratic twist of $A$ with ($2$-infinity Selmer) rank $1$. In particular, the existence of non-trivial endomorphisms obstructs the method in its current form\footnote{if $\End~A$ is an order in a quadratic field, for example, then the rank of $A$ is always even.}, and indeed all cited works impose technical conditions which imply that $\End A = \Z$.


As an application of our more general version of Theorem \ref{thm:main}, we prove, in Corollary \ref{main_kummer_cor_intro} below, the first result of the type just indicated that allows $A$ to have a bigger endomorphism ring. On taking $k=\F_2$ (in which case one again has $\End(A)=\Z$), our results specialise to those of \cite{bartelmorgan2025}*{Section 7}.

To state the result, we introduce the following two conditions, which are the analogues of \cite{bartelmorgan2025}*{Conditions 5.1 and 7.1}. We refer to \cite{bartelmorgan2025}*{Section 7} for a discussion of these conditions in the case $k=\F_2$ and their relationship with conditions present in the earlier cited results.

The first condition is relative to a choice of finite Galois extension $L/\Q$, which we fix now. For the application to rational points we will take $L=\bar{\Q}^{\ker \zeta}$ to be the splitting field of $\zeta$, though it will be convenient for setting notation to allow more general $L$ for now.   If we  take $L=\Q$ then the condition specialises to Condition \ref{cond:no_non_triv_subs}, but in general it is stronger. We assume that $\Sigma$ contains all places that ramify in $L/\Q$.  

\begin{condition} \label{cond:weak_no_non_triv_subs_intro}
Let $\Gamma$ be the image of $\Gal(L(A[4])/L)$ under $\gamma$. Then the condition is that:
\begin{itemize}
    \item[(i)] the map $k=\cO/2\cO\to \End A[2]$ is an isomorphism onto the ring of endomorphisms of $A[2]$ that commute with $\Gamma$, and
    \item[(ii)] $A[2]$ has no proper non-trivial subgroups that are invariant under $\Gamma$.
\end{itemize}
\end{condition}

To state the second condition, we recall the definition of the systematic subspace from \cite{bartelmorgan2025}*{Definition 4.57}.

\begin{definition} \label{def:systematic_subspace}
Let $b=(b_v)_{v\in \Sigma}\in \prod_{v\in \Sigma}\Q_v^{\times}/\Q_v^{\times 2}$. 
The \textit{systematic subspace} $\cS_b$ is defined as the subspace of $H^1(L/\Q,A[2])$ consisting of those elements which, for all $v\in \Sigma$, satisfy the Selmer conditions associated to $b_v$. That is, we have
$$\cS_b=\ker\Big(H^1(L/\Q,A[2]) \stackrel{\oplus_{v\in \Sigma}\res_v}{\longrightarrow}\bigoplus_{v\in \Sigma}H^1(\Q_v,A[2])/\im(\delta_{b_v,v})\Big),$$ 
where  $\delta_{b_v,v}\colon A_{b_v}(\Q_v)/2A_{b_v}(\Q_v)\hookrightarrow H^1(\Q_v,A_{b_v}[2])\cong H^1(\Q_v,A[2])$ is the composition of the Kummer map associated to the quadratic twist of $A$ by $b_v$  with the isomorphism $H^1(\Q_v,A_{b_v}[2])\cong H^1(\Q_v,A[2])$ arising from the canonical identification of $A_{b_v}[2]$ with $A[2].$
\end{definition}

The relevance of the systematic subspace is that, if $d$ is any squarefree integer such that $d\equiv b$ in $\prod_{v\in \Sigma}\Q_v^{\times}/\Q_v^{\times 2}$ and such that all primes $p\notin \Sigma$ dividing $d$ split completely in $L/\Q$, then we have $\cS_b\subseteq \Sel_2(A_d/\Q).$ The presence of this constant subspace alters  the distribution of $2$-Selmer groups in the family of quadratic twists of $A$ by such $d$.

\begin{condition}\label{cond:Kummer_intro}
There exists $b\in \idelesmodsquaresset{\Q}{\Sigma}$ such that:
    \begin{itemize}
        \item[(i)] the systematic subspace $\cS_b$ (defined relative to $L/\Q)$ is generated over $k$ by $\zeta$, and 
        \item[(ii)] the involution $\dagger$ of $k$ is the identity and the parity $m_b$ of Theorem \ref{thm:main} is equal to $1$.
        \end{itemize}
 \end{condition}

For each squarefree integer $d$, denote by $Y_{\zeta,d}$ the $2$-covering of $A_d$ associated to $\zeta$. This is a torsor under $A_d$ equipped with an involution $\iota_d$ compatible with multiplication by $-1$ on $A_d$. We first give an unconditional result on the number of squarefree $d$ for which $Y_{\zeta,d}$ has no Brauer--Manin obstruction to the Hasse principle. In the statement, we denote by $\textup{Br}(Y_{\zeta,d})$ the Brauer group of $Y_{\zeta,d}$, and by $Y_{\zeta,d}(\bA_\Q)^{\Br(Y_{\zeta,d})}$ the Brauer--Manin set, see e.g. \cite{CT-Skoro}*{\S 13.3.1}.

\begin{theorem}[= Corollary \ref{cor:soluble_2coverings_0}]  \label{thm:2-covering_intro}
 Assume that Conditions \ref{cond:weak_no_non_triv_subs_intro} and \ref{cond:Kummer_intro} hold with $L=\bar{\Q}^{\ker \zeta}$, the splitting field of $\zeta$.  Then we have
  \[
    \#\{d\in \Z : d\text{ squarefree, } |d|<X, Y_{\zeta,d}(\bA_\Q)^{\Br(Y_{\zeta,d})}\neq \emptyset\} \asymp X(\log X)^{\frac{1}{[L:\Q]}-1}.
  \]
  Moreover, when squarefree integers $d$ for which $Y_{\zeta,d}$ is everywhere locally soluble are ordered by $|d|$, a positive proportion satisfy $Y_{\zeta,d}(\bA_{\Q})^{\Br(Y_{\zeta,d})}\neq \emptyset$.
\end{theorem}

 Now, for a squarefree integer $d$, denote by $\widetilde{Y}_{\zeta,d}$ the blow up of $Y_{\zeta,d}$ at the fixed points of the involution $\iota_d$. There is a natural degree $2$ morphism $f_d\colon \widetilde{Y}_{\zeta,d}\to \sX_{\zeta}$. In particular, if $Y_{\zeta,d}(\Q)$ is non-empty then the same is true of $\sX_{\zeta}(\Q)$. In fact, since the class $\zeta$ is non-trivial, we have $Y_{\zeta,d}(\Q)\neq \emptyset$ if and only if $\widetilde{Y}_{\zeta,d}(\Q)\neq \emptyset$, and a natural disjoint union decomposition
\[\sX_{\zeta}(\Q)=\bigsqcup_{d\in \Z \textup{ sq. free}}f_d\big(\widetilde{Y}_{\zeta,d}(\Q)\big).\] By a well-known result of Manin, the Brauer--Manin obstruction explains all failures of the Hasse principle for torsors under abelian varieties, conditional on finiteness of Shafarevich--Tate groups. As a result, we deduce, at the end of Section \ref{sec:Kumm_Var}, the following consequence for the existence of rational points on Kummer varieties.

\begin{corollary} \label{main_kummer_cor_intro}
  In addition to the assumptions of Theorem \ref{thm:2-covering_intro}, assume that the $2$-primary parts of the Shafarevich--Tate groups of all quadratic twists of $A$ are finite.
    Then we have
    \[\#\{d\in \Z  :d\text{ squarefree, } |d|<X, f_d\big(\widetilde{Y}_{\zeta,d}(\Q)\big)\neq \emptyset\} \asymp  X(\log X)^{\frac{1}{[L:\Q]}-1},\]
    and, in particular, $\sX_\zeta(\Q)\neq \emptyset$.
\end{corollary}

\begin{remark}
The condition that $\cS_b$ be generated over $k$ by $\zeta$ (part (i) of Condition \ref{cond:Kummer_intro}) ensures in particular that $\sX_{\zeta}$ is everywhere locally soluble. Thus Corollary \ref{main_kummer_cor_intro} can be viewed as giving conditions under which $\sX_\zeta$ satisfies the Hasse principle.
\end{remark}

\begin{acknowledgements}
 Both authors are supported by EPSRC programme grant ``Unifying Arithmetic Statistics'', award reference UKRI4256.
We thank Sam Frengley for writing the appendix to this paper, which gives a source of examples for Case (1) of Theorem \ref{thm:main}. 
\end{acknowledgements}

\subsection*{AI disclosure} Prior to making the final version of the paper available we used an LLM for proofreading, which led to some minor corrections being made. In addition, the change of variable and parameter choices in Remark \ref{rmk:wil00b_change_var} were found with assistance of an LLM. See   Section \ref{sec:usage-generative-ai} for a separate discussion of the use of AI in the appendix.

\section{Constant Selmer rank parity}\label{sec:constSelRank}
Let $\bk$ be a field, and let $(V,Q)$ be a quadratic $\bk$-space, meaning that
$V$ is a $\bk$-vector space, and $Q\colon V\to \bk$ is a \emph{quadratic form}, i.e. a function
such that the associated map $(\cdot,\cdot)_Q\colon V\times V\to \bk$, $(a,b)\mapsto Q(a+b)-Q(a)-Q(b)$
is bilinear and such that one has $Q(av) = a^2Q(v)$ for all $a\in \bk$ and $v\in V$. A subspace
$U$ of $V$ is \emph{Lagrangian} or \emph{maximal isotropic} if one has $U^\perp = U$ with respect to $(\cdot,\cdot)_Q$
and $Q(U)=0$. The space $(V,Q)$ is \emph{metabolic} if $V$ is finite-dimensional, the form $(\cdot,\cdot)_Q$
is non-degenerate, and $V$ contains a Lagrangian subspace.

From now on, assume that $(V,Q)$ is metabolic.
\begin{lemma}
  Let $X$ be a Lagrangian subspace of $V$ and let $W$ be a subspace of $V$
  satisfying $Q(W)=0$. Then $Z=(W^\perp \cap X) + W$ is a Lagrangian subspace
  of $V$.
\end{lemma}
\begin{proof}
  We certainly have $Q(Z)=0$, and in particular $Z\subset Z^\perp$. To prove the
  reverse inclusion, we compare dimensions: we have
  \begin{eqnarray*}
    \dim Z^\perp & = & \dim((W^\perp\cap X)^\perp \cap W^\perp)\\
                 & = & \dim((W + X) \cap W^\perp)\\
                 & = & \dim(W + X) + \dim W^\perp - \dim(W^\perp + X + W)\\
                 & = & \dim(W + X) + \dim W^\perp - \dim(W^\perp + X)\\
                 & = & \dim W + \dim X - \dim(W\cap X) + \dim W^\perp - \dim W^\perp - \dim X + \dim(W^\perp\cap X)\\
                 & = & \dim(W^\perp\cap X) + \dim W - \dim(W\cap X)\\
                 & = & \dim Z,
  \end{eqnarray*}
  where we have used that $W\subset W^\perp$, so that $W^\perp+X+W = W^\perp+X$ (4th equality) and $W\cap X = W^\perp\cap X\cap W$ (final equality).
\end{proof}

\begin{lemma}
  Let $X$, $Y$, $Z$ be Lagrangian subspaces of $V$. Then we have
  $$
    \dim((X+Y)\cap Z) \equiv \dim((X\cap Z)+(Y\cap Z))\pmod 2.
  $$
\end{lemma}
\begin{proof}
  The proof is identical to that of \cite{MR3043582}*{Lemma 2.3}, replacing  the use of \cite{MR3043582}*{Lemma 2.2} in the proof with Lemma 2.1 above.
\end{proof}

\begin{proposition}\label{prop:LagrIntersections}
   Let $X$, $Y$, $Z$ be Lagrangian subspaces of $V$. Then we have
   $$
    \dim(X\cap Y) +\dim(Y\cap Z) + \dim(X\cap Z) \equiv \tfrac12\dim V = \dim X = \dim Y = \dim Z\pmod 2.
   $$
\end{proposition}
\begin{proof}
  The proof is identical to that of \cite{MR3043582}*{Proposition 2.4}, replacing  the use of \cite{MR3043582}*{Lemma 2.3} in the proof with Lemma 2.2 above.
\end{proof}

\begin{notation}
For a squarefree integer $d$ and a place $v$ of $\Q$, denote by $d_v$ the image of $d$ in $\Q_v^{\times}/\Q_v^{\times 2}$. Let $A$ and $k$ be as in the introduction. 
Given $a\in \Q_v^{\times}/\Q_v^{\times 2}$, define $\eta(a)\in \Z/2\Z$ by
\[\eta(a)=\dim_k A\big(\Q_v)/\Norm A(\Q_v(\sqrt{a})\big)  \pmod 2, \]
where $\Norm\colon A\big(\Q_v(\sqrt{a})\big)\to A(\Q_v)$ denotes the norm (or trace) map sending $x\in A\big(\Q_v(\sqrt{a})\big)$ to $\sum_{\sigma \in  \Gal(\Q_v(\sqrt{a})/\Q_v)}\sigma(x).$
\end{notation}

\begin{theorem} \label{thm:selmer_parity}
  Assume that $\dagger$ is the identity.  Let $d$ be a squarefree integer. Then we have
  $\dim_k \Sel_2(A_d/\Q)\equiv \dim_k \Sel_2(A/\Q)  +\sum_{v\in \Sigma}\eta(d_v)\pmod 2$. 
\end{theorem}
\begin{proof}
In the case $k=\F_2$ this is \cite{MR3951582}*{Theorem 10.12} (which generalises the argument of \cite{MR3043582}*{Theorem 3.9}  to higher dimensions). We adapt the argument to general $k$. 

Since $A_d$ is a quadratic twist of $A$, we have a canonical isomorphism $A_d[2]\cong A[2]$, which identifies the corresponding Weil pairings. Moreover, in \cite{shu2025quadraticspacesselmergroups}*{Section 3}
Shu defines ``extended'' $k$-valued $k$-bilinear Weil pairings on $A[2]$ and $A_d[2]$ and the above identification
is compatible with these also (the $k$-bilinearity requires triviality of $\dagger$). We use the isomorphism $A_d[2]\cong A[2]$ to identify $H^1(\Q,A[2])$ with $H^1(\Q,A_d[2])$, and make corresponding identifications locally at each place of $\Q$. Having made this identification, we denote by $\delta_{d,v}$ the Kummer map $A_d(\Q_v)/2A_d(\Q_v)\hookrightarrow H^1(\Q_v,A[2])$. We denote by $\delta_v\colon A(\Q_v)/2A(\Q_v)\hookrightarrow H^1(\Q_v,A[2])$ the corresponding Kummer map for $A$.
For a set $S$ of places of $\Q$, containing the real place, let $H^1_S(\Q,A[2])\subset H^1(\Q,A[2])$ be the group of cocycles
that are unramified outside $S$.  

 Let $\cP(d)$ denote the set of prime divisors of $d$ that are
not in $\Sigma$ and set $S=\Sigma\cup \cP(d)$. Define $V=\prod_{v\in S}H^1(\Q_v,A[2])$,
  $X =  \prod_{v\in S}\im(\delta_{v})$, $Y =  \prod_{v\in S}\im(\delta_{d,v})$,
  and $Z\subset V$ to be the image of $H^1_S(\Q,A[2])$ under the product of restriction maps.
  By \cite{MR2915483}*{Proposition 3.6(a)}, the principal polarisation on $A$ is induced by a rational symmetric line bundle. Hence, by
\cite{shu2025quadraticspacesselmergroups}*{Theorem 1.3}, there is a $k$-valued quadratic
  form $Q$ on $V$
  such that $(V,Q)$ is
  a metabolic space in our sense, and $X$ and $Y$ are Lagrangian subspaces (as with the extended Weil pairing, the existence of such a quadratic form uses the assumption that $\dagger$ is trivial). 
  Moreover, by construction the form $Q$ only depends on the isomorphism class of $V$ and on the $\F_2$-valued quadratic forms denoted $q_v'$ in \cite{shu2025quadraticspacesselmergroups}.
  By \cite{MR3951582}*{Lemma 10.6}, the latter are invariant under quadratic twists, and therefore so is $Q$. In particular, $Z$ is also a Lagrangian subspace of $(V,Q)$.
  Since we have full rational $2$-torsion, the group
  $\sha^1(\Q,A[2])=\ker(H^1(\Q,A[2])\to \prod_vH^1(\Q_v,A[2]))$ is trivial,
  so by definition we have $\Sel_2(A/\Q) \cong X\cap Z$ and $\Sel_2(A_d/\Q)\cong Y\cap Z$.
  By Proposition \ref{prop:LagrIntersections} we have
  \begin{eqnarray*}
      \dim_k\Sel_2(A_d/\Q)+  \dim_k\Sel_2(A/\Q) &\equiv&\sum_{v\in S}\big(\dim_k\im (\delta_v)\cap \im(\delta_{d,v})+\dim_k\im(\delta_v)\big)\pmod 2\\
      &\equiv &\sum_{v\in S} \dim_k\im (\delta_v)/(\im (\delta_v)\cap \im(\delta_{d,v})\big)\pmod 2.
  \end{eqnarray*}
  By \cite{MR3519097}*{Lemma 4.3}, for $v\in S\setminus \Sigma$ we have $\im(\delta_v)\cap \im(\delta_{d,v})=0$.
Thus the contribution to the sum at such places is 
\[\dim_k\im(\delta_v)=\dim_kA(\Q_v)/2A(\Q_v)=\dim_kA[2]\equiv 0 \pmod 2,\]
where the second equality follows from \cite{MR1370197}*{Proposition 3.9}, and the
congruence follows from the fact that the extended Weil pairing endows $A[2]$ with a non-degenerate, $k$-bilinear
alternating pairing \cite{shu2025quadraticspacesselmergroups}*{Corollary~3.3}.
  
For the remaining places, by \cite[Lemma 4.1]{MR3519097}, the map $\delta_v$ induces an isomorphism
\[
  A(\Q_v)/\Norm A(\Q_v(\sqrt{d}))\cong \im (\delta_v)/(\im (\delta_v)\cap \im(\delta_{d,v})),
\]
from which the result follows.
\end{proof}

\begin{corollary}
  Assume that $\dagger$ is the identity. Let $d$, $d'\in \Z$ be squarefree and such
  that $d\equiv d' \in \idelesmodsquaresset{\Q}{\Sigma}$. Then we have
  $\dim_k \Sel_2(A_d/\Q)\equiv \dim_k \Sel_2(A_{d'}/\Q)\pmod 2$.
\end{corollary}

\begin{proof}
Immediate from Theorem \ref{thm:selmer_parity}.
\end{proof}

\section{Proof of the main theorem}

In this section, we prove the main result of the paper, Theorem \ref{thm:main_body}. When $k=\F_2$, this is  \cite{bartelmorgan2025}*{Theorem 1.1}. We will prove Theorem \ref{thm:main_body} by building on the results of that work. 
 
Fix a finite Galois extension $L/\Q$, and assume that $\Sigma$ contains all
places that ramify in $L$.  As in the statement of Condition \ref{cond:weak_no_non_triv_subs_intro}, we let $\Gamma$ be the image of $\Gal(L(A[4])/L)$ under $\gamma$.

For $b\in \idelesmodsquaresset{\Q}{\Sigma}$, let $\FbL$ be the set of all squarefree
integers $d$ satisfying $d\equiv b$ in $\idelesmodsquaresset{\Q}{\Sigma}$ and such that
all prime divisors of $d$ not in $\Sigma$  split completely in $L/\Q$. In particular, $\FbL[b][\Q]$
is the set $\FbL[b][]$ from the introduction.
For $X\in \R$, let $\FbL(X)=\{d\in \FbL: |d|<X\}$. As in the proof of Theorem \ref{thm:selmer_parity}, for a set $S$ of places of $\Q$ containing the real place, we denote by $H^1_S(\Q,A[2])\subset H^1(\Q,A[2])$  the group of cocycles
that are unramified outside $S$. For a squarefree integer $d$, we denote by $\cP(d)$ the set of prime divisors of $d$ that are not in $\Sigma$.

We recall some notation from \cite{bartelmorgan2025}*{\S 4}.
For the rest of the section, fix $r\in \Z_{\geq 1}$, and write $B=A^r$.
This is a principally polarised abelian variety, with the ``diagonal'' polarisation,
induced by that on $A$. Every element of $\Gamma$ acts diagonally on $B[2]=A[2]^r$,
and we sometimes abuse notation by also denoting by $\Gamma$ the image in $\End B[2]$.  
For a squarefree integer $d$, let
\begin{eqnarray*}
    V'(d) & = & H^1_{\Sigma\cup \cP(d)}(\Q,B[2]),\\
    Z'(d) & = & \bigoplus_{v\in \Sigma\cup \cP(d)}\im\delta_{d,v}\subset \prod_{v\in \Sigma\cup \cP(d)}H^1(\Q_v,B[2]).
\end{eqnarray*}
Here $\delta_{d,v}\colon B_d(\Q_v)/2B_d(\Q_v)\hookrightarrow H^1(\Q_v,B[2])$ is the multiplication-by-$2$ Kummer map associated to $B_d$, whose target we identify with $H^1(\Q_v,B[2])$ via the canonical identification of  $B[2]$ with $B_d[2]$.

We decompose each of $V'(d)$ and $Z'(d)$ into two direct summands as follows.
For $m\in \Z$ nonsquare, let $\psi_m\colon \Gal(\bar{\Q}/\Q)\to \F_2$ be the quadratic character associated to $\Q(\sqrt{m})/\Q.$ 
Define $V_0 = H^1_{\Sigma}(\Q,B[2])$ and define $V(d)$ to be the subgroup of $V'(d)$
generated by maps $\Gal(\bar{\Q}/\Q)\to B[2]$ of the form $\psi_px$ for all
$p\in \cP(d)$ and $x\in B[2]$. Next, define $Z_0=\bigoplus_{v\in \Sigma}\im\delta_{d,v}$
and $Z(d) = \bigoplus_{v\in \cP(d)}\im\delta_{d,v}$. We evidently have
$$
V'(d) = V_0\oplus V(d)\quad\text{and}\quad Z'(d) = Z_0\oplus Z(d).
$$
By \cite{bartelmorgan2025}*{Lemma 2.1}, we further have $Z(d) = \bigoplus_{v\in \cP(d)}\delta_{d,v}(B[2])$. As in \cite{bartelmorgan2025}*{Definition 4.12} this allows us to define the support of an element of $V'(d)\times Z'(d)$. 

\begin{definition}[\cite{bartelmorgan2025}, Definition 4.12]
Let  $(v',z')\in V'(d)\times Z'(d)$. We can uniquely write
$$
  v'=\Big(v_0,\sum_{p\in \cP(d)}\psi_px_p\Big),\quad
  z' = \left(z_0,(\delta_{d,p}(y_p))_{p\in \cP(d)}\right)
$$
with $v_0\in V_0$, $z_0\in Z_0$, and $x_p,y_p\in B[2]$ for all $p\in \cP(d)$.
The \textit{support} of $(v',z')$ is then
$$
  \{(x_p,y_p): p\in \cP(d)\}\subset B[2]^2.
$$
\end{definition}

Below, we will think of an element of $V'(d)$ as an $r$-tuple of elements of
$H^1(\Q,A[2])$ using the identification $H^1(\Q,B[2])=H^1(\Q,A[2]^r)=H^1(\Q,A[2])^r$.
For $i\in \{1,2\}$, we write $\pi_i\colon B[2]^2\to B[2]$ for the projection onto the $i$-th factor. The relevance of the support of an element of $V'(d)\times Z'(d)$ is due to the following lemma.

\begin{lemma} \label{lem:is_injection_criteria}
Let $(v',z')\in V'(d)\times Z'(d)$, let $T$ be its support. Then the $r$-tuple of
elements of $H^1_{\Sigma\cup \cP(d)}(\Q,A[2])$ corresponding to $v'$ consists
of $r$ vectors that are $k$-linearly dependent in  
\[\frac{H^1(\Q,A[2])}{ H^1_\Sigma(\Q,A[2])+\delta_{d}(A[2]) } \]
if and only if there exist $\bfw\in B[2]^2$ and a $k$-vector subspace
$M\subseteq k^r$ of codimension $1$ such that $\pi_1(T+\bfw)\subseteq A[2]\otimes_k M$.
Here we view $A[2]\otimes_k M$ as a subspace of $ A[2]\otimes_kk^r=A[2]^r$.
\end{lemma}

\begin{proof}
When $k=\F_2$, this is \cite[Lemma 4.16]{bartelmorgan2025}. The proof carries over to our case: in the notation of the proof of \cite[Lemma 4.16]{bartelmorgan2025}, take $\lambda_1,...,\lambda_r\in k$ and then proceed analogously. 
\end{proof}

Let $e\colon B[2]\otimes_{\F_2} B[2]\to \F_2$ be the Weil pairing on $B[2]$, but valued in $\F_2$, so that the usual Weil pairing $e_2$ satisfies $e_2 = (-1)^e$. Define the quadratic form $q\colon B[2]^2\to \F_2$ by $q(\bfu) = e(\pi_1(\bfu),\pi_2(\bfu))$. Then $(B[2]^2,q)$ is a metabolic quadratic $\F_2$-space in the sense of Section \ref{sec:constSelRank}. Below we will implicitly refer to this quadratic structure. For $b\in \prod_{v\in \Sigma}\Q_v^{\times}/\Q_v^{\times 2}$, recall from Definition \ref{def:systematic_subspace} the definition of the systematic subspace $\cS_b\subseteq H^1(L/\Q,A[2])$. 

With Lemma \ref{lem:is_injection_criteria} in hand, we can extract the following theorem from the results of \cite{bartelmorgan2025}*{Section 4}. 

\begin{theorem} \label{thm:inj_moments}

Let $L/\Q$ be a finite Galois extension and let $b\in \idelesmodsquaresset{\Q}{\Sigma}$ be such that $\FbL$ is non-empty. Then we have 
\begin{eqnarray*}
 \lim_{X\rightarrow \infty} \frac{1}{\#  \FbL(X)}\sum_{d\in  \FbL(X)}
  \#\Inj_k\bigg(k^r,\frac{\Sel_2(A_{d}/\Q)}{\delta_{d}(A[2])+\cS_{b}}\bigg)   
=  \frac{1}{ \#\cS_{b}^r} \sum_{\substack{W\subseteq B[2]^2\textup{ max iso. $\F_2$-subspace}\\W\textup{ satisfies }(\star)}}\sY(W),
\end{eqnarray*}
where $\sY(W)$ is defined as in \cite{bartelmorgan2025}*{Definition 4.54}, and where the condition in the sum on the right hand side is:  
\begin{equation*}
  \textup{there is no }k\textup{-subspace }N\subseteq k^r \textup{of codimension }1\text{ such that }\pi_1(W)\subseteq A[2]\otimes_k N.\tag{$\star$}
\end{equation*}
\end{theorem}

\begin{proof}
  When $k=\F_2$, this is \cite{bartelmorgan2025}*{Theorem 4.61}. 
  Note that the set $\FbL$ is equal to the set $d_0\cF_c$ in ibid., and the hypothesis that $\FbL$ be non-empty is equivalent to the hypothesis that $c\in S$ in ibid. The proof
  of the general case is the same, with condition $(\star)$ being
  dictated by Lemma \ref{lem:is_injection_criteria}.
\end{proof}

To make further progress, we impose the following assumption. 

\begin{assumption} 
For the rest of this section, we assume that Condition \ref{cond:weak_no_non_triv_subs_intro} is satisfied.
\end{assumption}

Our aim is to evaluate the right-hand side of the displayed formula in the statement of Theorem \ref{thm:inj_moments}.  It is shown in \cite{bartelmorgan2025}*{Corollary 5.20} that $\sY(W)=0$ unless $\pi_1(W)\subseteq B[2]=A[2]^r$ is invariant under $\Gamma$. This $\Gamma$-invariance is a strong restriction in our setting, as the following lemma shows. The proof makes crucial use of Condition \ref{cond:weak_no_non_triv_subs_intro}.
 
\begin{lemma} \label{simple_subspace_lemma}
Let $r$ be a positive integer.
Then every $\Gamma$-invariant
$\F_2$-vector subspace of $A[2]^r=A[2]\otimes_kk^r$ has the form $A[2]\otimes_k T$ for some $k$-vector subspace $T\subseteq k^r$. 
\end{lemma}

 
\begin{proof}
The proof is essentially the same as \cite[Lemma 5.21]{bartelmorgan2025}, which proves the result when $k=\F_2$.  For convenience, we give the full argument in the current setting. 
Let $R$ be the subring of $\End_k(A[2])$ generated by $\Gamma$ (\textit{not} the sub $k$-algebra generated by $\Gamma$), and let $M$ be a $\Gamma$-invariant
$\F_2$-vector subspace of $A[2]^r$. Thus $M$ is naturally an $R$-submodule of $A[2]\otimes_k k^r$. Even though $M$ is not assumed to be a $k$-vector space, $\Hom_R(M,A[2])$ is naturally a $k$-vector space, since $A[2]$ is and since all elements of $\Gamma$ (hence all elements of $R$) commute with all elements of $k$. Consider the $k$-linear map
\[\Theta\colon \Hom_k(k^r,k)\rightarrow \Hom_R(M,A[2])\]
sending $\phi$ to the restriction of $1\otimes \phi$ to $M$. Let $N$ be the kernel of $\Theta$, so that we have an induced injection 
\begin{equation} \label{inj_to_homs_xi_map}
  \Hom_k(k^r,k)/N\hookrightarrow \Hom_{R}(M,A[2]).
\end{equation}
Let $s=\dim_k N$. The collection of subspaces of $A[2]\otimes_kk^r$ of the form $A[2]\otimes_k T$
is stable under the action of $\GL_r(k)$ on the second factor of $A[2]\otimes_k k^r$, as is the collection of $\Gamma$-invariant $\F_2$-subspaces of $A[2]\otimes_k k^r$.
Consequently, acting by an element of $\GL_r(k)$ if necessary, we can assume that $N$
is the span of the first $s$ coordinate projections, hence we have
\[M\subseteq 0\times A[2]^{r-s}=A[2]\otimes_k (0\times k^{r-s}).\]
We will show that this containment is in fact an equality. Since Condition \ref{cond:weak_no_non_triv_subs_intro} is satisfied,
$A[2]$ is a simple $R$-module. In particular, the $R$-submodule $M$ of $A[2]^r$ is semisimple,
and every simple $R$-submodule of $M$ is isomorphic to $A[2]$. Thus, as $R$-modules, we have $M\cong A[2]^t$ for some
integer $t\geq 0$. Comparing cardinalities,  it suffices to show that $t\geq r-s$.
Further, since
we have assumed that $\End_R(A[2])=k$, we have
\[\dim_k \Hom_R(M,A[2])=\dim_k \Hom_R(A[2]^t,A[2])=\dim_k \End_R(A[2])^t=t.\] 
Taking dimensions in \eqref{inj_to_homs_xi_map} gives the desired inequality.  
\end{proof}

As we detail in the proof of Lemma \ref{evaluating_combinatorial_moments} below, combining Lemma \ref{simple_subspace_lemma} with \cite{bartelmorgan2025}*{Corollary 5.20} allows us to replace the right-hand side of the displayed formula in the statement of Theorem \ref{thm:inj_moments} with the quantity 
\begin{equation} \label{eq:RHS_moments}
    \frac{1}{ \#\cS_{b}^r} \sum_{\substack{W\subseteq B[2]^2\textup{ max iso.~}  \F_2\textup{-subspace}\\\pi_1(W)=B[2]  }}\sY(W). 
\end{equation} 
This latter quantity is the subject of \cite{bartelmorgan2025}*{Theorem 5.41}. We now study the object denoted $\mathscr{A}^\Gamma$ in the statement of that result. To define this quantity, as in  \cite{bartelmorgan2025}*{Section 5.4} we write
\[\sA=\{\phi \in \End_{\F_2}(B[2])~:~e(u,\phi(u))=0\textup{ for all }u\in B[2]\} \]
and take $\sA^\Gamma$ to be the subset of $\sA$ consisting of those elements $\phi\in \sA$ that commute with all elements of $\Gamma$.


For a field $\F$, write $\M_r(\F)$ for the $\F$-algebra of $r\times r$ matrices over $\F$.
Since we have $B[2]=A[2]^r=A[2]\otimes_{\F_2}\F_2^r,$ we have a natural isomorphism
$\End_{\F_2}(B[2])\cong \End_{\F_2}(A[2])\otimes_{\F_2} \M_r(\F_2)$. Under this identification,
an element $\gamma \in \Gamma$ operates on $B[2]$ as the endomorphism $\gamma \otimes \id$. 
Write $\End_\Gamma(B[2])$ for the ring of $\F_2$-linear endomorphisms of $B[2]$ commuting with all elements of $\Gamma$. A consequence of  Condition  \ref{cond:weak_no_non_triv_subs_intro} is that we have induced isomorphisms
\begin{equation} \label{eq:endomorphism_identification}
\End_\Gamma(B[2])\cong \End_{\Gamma}(A[2])\otimes_{\F_2}\M_r(\F_2)=k\otimes_{\F_2}\M_r(\F_2)=\M_r(k).
\end{equation}
Denote by $\uH_r(k)$ the subgroup of $\M_r(k)$ consisting of `Hermitian' matrices,
i.e. those matrices $M=(m_{ij})$ for which $m_{ji}=m_{ij}^\dagger$ for all $i,j.$ 

\begin{lemma} \label{lemma:end_lift}
Every element of $H_r(k)$ lifts to an element of $\End(B)$  invariant under the Rosati involution (associated to the product polarisation). 
\end{lemma}

\begin{proof}
Let us temporarily denote by $\ddagger$ the Rosati involution on $K=\Frac(\cO)=\End(A)\otimes \Q$. We first claim that any element of $k$ invariant under $\dagger$ lifts to an element of $\cO$ invariant under $\ddagger$. Indeed, if $\ddagger$ is the identity this is clear, so suppose otherwise. 
Assumption \ref{ass:k} ensures that $2$ is inert in $K/\Q$, hence $K/K^\ddagger$ has residue degree $2$, $\dagger$ acts non-trivially on $k=\cO/2\cO=\cO_K/2\cO_K$, and $k^\dagger=\cO_{K^\ddagger}/2\cO_{K^\ddagger}$. Finally, $2\cO^\ddagger=2\cO\cap \cO^\ddagger$ is a prime ideal of $\cO^\ddagger$, and the natural map $\cO^\ddagger/2\cO^\ddagger\to \cO_{K^\ddagger}/2\cO_{K^\ddagger}\cong k^\dagger$ is an isomorphism.

To complete the proof of the lemma, note that the Rosati involution on $B$ acts on $M_r(\cO)\subseteq \End(B)$ by applying $\ddagger$  to each entry, then transposing the resulting matrix. Consequently, to lift any element of $H_r(k)$, we simply lift each diagonal entry to an element of $\cO$ invariant under $\ddagger$, lift the entries above the diagonal arbitrarily, and then complete to the unique matrix invariant under the operation of applying $\ddagger$ and transposing.
\end{proof}

\begin{lemma} \label{lem:identifying_ends}
The isomorphism \eqref{eq:endomorphism_identification} induces an isomorphism $\mathscr{A}^\Gamma \cong H_r(k)$. 
\end{lemma}

\begin{proof}
Let $\phi=(\lambda_{ij})\in \M_r(k),$ viewed as an element of $\End_\Gamma(B[2])$ via the isomorphism \eqref{eq:endomorphism_identification}.
The Weil pairing $e$ on $B[2]$ is the $r$-fold direct sum of the Weil pairing $e'$ on $A[2]$. Thus, we have $\phi \in \sA^\Gamma$ if and only if, for all $(x_i)_{i=1}^r\in A[2]^r,$ we have 
\begin{equation} \label{weil_pairing_equation}
\sum_{i=1}^r\sum_{j=1}^re'(x_i,\lambda_{ij}x_j)=0.
\end{equation}
Suppose that we have $\phi \in \sA^\Gamma$.
Since each $\lambda_{ij}$ lifts to an endomorphism of $A$, we deduce that $\lambda_{ij}^\dagger$ is the adjoint of $\lambda_{ij}$ with respect to the Weil pairing.
Fix $i\in \{1,...,r\}$ and $x\in A[2]$. In \eqref{weil_pairing_equation} we take $x_i=x$ and $x_m=0$ for $i\neq m$. This gives $e'(x,\lambda_{ii}x)=0$. Since $x$ and $i$ were arbitrary,  we conclude that
\begin{equation} \label{eq:diagonal_hermitian}
    e'(x,\lambda_{ii}x)=0\quad \textup{ for all }i\in \{1,...,r\} \textup{ and } x\in A[2].
\end{equation}
Replacing $x$ with $x+y$ we deduce that we have
\[0=e'(x,\lambda_{ii}y)+e'(y,\lambda_{ii}x)=e'(x,(\lambda_{ii}-\lambda_{ii}^\dagger)y)\]
for all $x,y\in A[2]$. That is, we have $\lambda_{ii}=\lambda_{ii}^\dagger.$ 

Now, suppose we take \textit{any} $\lambda\in k$ with $\lambda =\lambda^\dagger$. The $r=1$ case of Lemma \ref{lemma:end_lift} gives that   $\lambda$ lifts to an endomorphism $\phi$ of $A$ that is invariant under the Rosati involution. Thus, for $x\in A[2]$, we have $e'(x,\lambda x)=e'(x,\phi(x))=0$, the final equality following from the fact that the Weil pairing on $A[2]$ associated to any symmetric homomorphism $A\to A^\vee$ is alternating; see e.g. \cite[Section 20]{MR282985}. Thus \eqref{eq:diagonal_hermitian} is equivalent to the condition that $\lambda_{ii}^\dagger=\lambda_{ii}$ for all $i$.
 
In the presence of Equation \eqref{eq:diagonal_hermitian}, Equation \eqref{weil_pairing_equation} is equivalent to
\[\sum_{i<j}\big(e'(x_i,\lambda_{ij}x_j)+e'(x_j,\lambda_{ji}x_i)\big)=0.\]
Fix $i\neq j$ and $x,y\in A[2]$. Taking $x_i=x, x_j=y$, and $x_m=0$ for $m\notin \{i,j\}$, we obtain
\[e'(x,\lambda_{ij}y)+e'(y,\lambda_{ji}x)=0.\]
Again using that $\lambda_{ij}^\dagger$ is the adjoint of $\lambda_{ij}$ with respect to the Weil pairing, we see that, since the above equation must hold for all $x,y\in A[2]$, we must have $\lambda_{ji}=\lambda_{ij}^\dagger.$ This proves that $\phi\in H_r(k)$.  Conversely, it is easy to see that any $\phi\in H_r(k)$ does satisfy \eqref{weil_pairing_equation}  for all $(x_i)_{i=1}^r\in A[2]^r,$ concluding the proof.
\end{proof}

As promised, we can now use  \cite{bartelmorgan2025}*{Theorem 5.41} to evaluate the   right-hand side of the displayed formula in the statement of Theorem  \ref{thm:inj_moments} (under the running assumption that  Condition  \ref{cond:weak_no_non_triv_subs_intro} is satisfied).

\begin{lemma} \label{evaluating_combinatorial_moments}
We have
\[\frac{1}{\#\cS_b^r}\sum_{\substack{W\subseteq B[2]^2\textup{ max iso. $\F_2$-subspace}\\W\textup{ satisfies }(\star)}}\sY(W)= \#\uH_r(k),
\]
where the condition in the sum is:  
\begin{equation*}
  \textup{there is no }k\textup{-subspace }N\subseteq k^r \textup{of codimension }1\text{ such that }\pi_1(W)\subseteq A[2]\otimes_k N.\tag{$\star$}
\end{equation*}
\end{lemma}

\begin{proof}  
By \cite{bartelmorgan2025}*{Corollary 5.20}, we have $\sY(W)=0$ unless $\pi_1(W)$ is stable under $\Gamma$.
Thus, by Lemma \ref{simple_subspace_lemma} and our assumption that Condition  \ref{cond:weak_no_non_triv_subs_intro} is satisfied,
the only maximal isotropic $\F_2$-subspaces $W$ that give a non-zero contribution to the sum are those
satisfying $\pi_1(W)=A[2]\otimes_kN$ for some $k$-subspace $N\subseteq k^r$.
If such a subspace also satisfies condition $(\star)$, then we have $\pi_1(W)=B[2]$. Thus, we may replace
the condition that $W$ satisfies $(\star)$ in the sum with the condition that $\pi_1(W)=B[2]$.

By Lemma \ref{lem:identifying_ends} and the discussion immediately preceding the
statement of that lemma,  $\sA^\Gamma$ identifies with the set $\uH_r(k)$ of
$r\times r$ Hermitian matrices over $k$, operating on $B[2]=A[2]^r$ in the natural way. By Lemma \ref{lemma:end_lift}, each element of $\sA^\Gamma$ lifts to an endomorphism of $B=A^r$ invariant under the Rosati involution. The result now follows from \cite{bartelmorgan2025}*{Theorem 5.41}. 
\end{proof}

\begin{theorem}\label{thm:moments_body}
  Suppose that Condition  \ref{cond:weak_no_non_triv_subs_intro} is satisfied. 
  Let $b\in \idelesmodsquaresset{\Q}{\Sigma}$ be such that $\FbL$ is non-empty,
  and let $\cS_b\subseteq H^1(L/\Q,A[2])$ be the systematic subspace. Let $r\in \Z_{\geq 0}$. 
  \begin{enumerate}[leftmargin=*,label=\upshape{(\arabic*)}]
    \item if $\dagger$ is the identity, then we have
      $$
      \lim_{X\to \infty} \frac{1}{\#\FbL(X)}\sum_{d\in \FbL(X)}\#\Inj_k\left(k^r,\frac{\Sel_2(A_d/\Q)}{\delta_d(A[2])\oplus \cS_b}\right) = q^{\tfrac{r(r+1)}{2}};
      $$
    \item if $\dagger$ is not the identity, then we have
      $$
      \lim_{X\to \infty} \frac{1}{\#\FbL(X)}\sum_{d\in \FbL(X)}\#\Inj_k\left(k^r,\frac{\Sel_2(A_d/\Q)}{\delta_d(A[2])\oplus \cS_b}\right) = q^{\tfrac{r^2}{2}}.
        $$
  \end{enumerate}
\end{theorem}
\begin{proof}
Combine Theorem \ref{thm:inj_moments} with Lemma \ref{evaluating_combinatorial_moments}.
\end{proof}

\begin{remark}
If  $L=\Q$, then $\cS_b$ is trivial. Consequently, Theorem \ref{thm:moments} is a
special case of Theorem \ref{thm:moments_body}.
\end{remark}

We are now ready to prove the main theorem. When $L=\Q$ this specialises to Theorem \ref{thm:main}. 

\begin{theorem}\label{thm:main_body}
  Suppose that Condition  \ref{cond:weak_no_non_triv_subs_intro}  is satisfied.
  Let $b\in \idelesmodsquaresset{\Q}{\Sigma}$ be such that $\FbL$ is non-empty, and
  let $n_b=\dim_k\cS_b$ be the $k$-dimension of the systematic subspace.
  \begin{enumerate}[leftmargin=*,label=\upshape{(\arabic*)}]
    \item\label{item:mainthm_orthog}
      If $\dagger$ is the identity, then there exists $m_b\in \{0,1\}$
      such that for all $d\in \FbL$ one has $\dim_k\Sel_2(A_d/\Q)\equiv n_b+m_b\pmod 2$,
      and for all $r\in \Z_{\geq 0}$ one has
      $$
        \lim_{X\to \infty}\frac{\#\{d\in \FbL(X): \dim_k\Sel_2(A_d/\Q)=\tfrac{2g}{[k:\F_2]} + n_b +m_b +2r\}}{\#\FbL(X)}
        = \prod_{j=1}^\infty(1+q^{-j})^{-1}\prod_{j=1}^{m_b+2r}\frac{q}{q^j-1}.
      $$
    \item\label{item:mainthm_unitary}
      If $\dagger$ is not the identity, then for all $r\in \Z_{\geq 0}$ one has
      $$\lim_{X\to \infty}\frac{\#\{d\in \FbL(X): \dim_k\Sel_2(A_d/\Q)=\tfrac{2g}{[k:\F_2]} + n_b+r\}}{\#\FbL(X)} =
        \prod_{j=0}^\infty(1+q^{-j-\tfrac12})^{-1}\prod_{j=1}^{r}\frac{q^{\tfrac12}}{q^j-1}.
      $$
    \end{enumerate}
\end{theorem}
 \begin{proof}
  \ref{item:mainthm_orthog}
  It follows from \cite{NguyenWood}*{Theorem 4.1} that for each $m\in \{0,1\}$ there is at most one probability
  distribution $\bP$ on the class of isomorphism classes of finite-dimensional
  $k$-vector spaces of dimension $\equiv m\pmod 2$ such that for all
  $r\in \Z_{\geq 0}$ one has
  $$
    \sum_{i=0}^\infty\bP(k^{2i+m})\#\Inj_k(k^r,k^{2i+m})=q^{r(r+1)/2}.
  $$
  It therefore suffices to show that the probability distributions of
  Theorem \ref{thm:main_body} part \ref{item:mainthm_orthog} on the space of all even-dimensional,
  respectively all odd-dimensional $k$-vector spaces really do have the
  moments claimed in Theorem \ref{thm:moments_body} \ref{item:moments_orthog}. The proof of that claim is essentially identical to
  the proof of the analogous claim in \cite{MR1292115}*{Lemma 19}, replacing
  $2$ in that proof by $q$.

\ref{item:mainthm_unitary}
  We will apply \cite{sawin2024momentproblemrandomobjects}*{Proposition 6.2}
  with $R=S=k$. In this case one has, using the notation of ibid., $n=1$, $K_1=k$,
  $q_1=q$. Let $N=k^r$ for some $r\in \Z_{\geq 0}$. The $\Ext^1$-groups are all
  trivial, and the inner sum in the expression for $v_{\cL_S,N}$ simply runs
  over $k$-modules $N_{\alpha}=k^{e+r}$. For such an $N_{\alpha}$, we have $M_{N_{\alpha}}=q^{(e+r)^2/2}$
  by Theorem \ref{thm:moments} part \ref{item:moments_unitary}. Thus, we obtain
  \begin{eqnarray}\label{eq:moments_unitary}
    v_{\cL_S,N} & = & \frac{1}{q^{r(r-1)/2}\prod_{j=1}^r(q^j-1)}\cdot \sum_{e=0}^{\infty}\left(\frac{(-1)^eq^{(e+r)^2/2}}{q^{er}\prod_{j=1}^e(q^j-1)}\right)\nonumber\\
                & = & \frac{q^{r/2}}{\prod_{j=1}^r(q^j-1)}\cdot\left(\sum_{e=0}^{\infty}\frac{q^{e^2/2}}{\prod_{j=1}^e(1-q^j)}\right).
  \end{eqnarray}
  In the right hand factor, the degree of the denominator, as a polynomial in $q$, is $e(e+1)/2$,
  so that the sum converges. Thus, by \cite{sawin2024momentproblemrandomobjects}*{Proposition 6.2}
  the moments of Theorem \ref{thm:moments_body} part \ref{item:moments_unitary} determine a unique
  distribution $\bP$ on the class of isomorphism classes of finite-dimensional $k$-vector spaces,
  which satisfies $\bP(k^d) = v_{\cL_S,k^d}$ for all $d\in \Z_{\geq 0}$.
  The first factor in \eqref{eq:moments_unitary}
  is equal to the proportionality factor in Theorem \ref{thm:main_body} part \ref{item:mainthm_unitary}.
  The second factor, which does not depend on $r$, must therefore equal the constant
  $\prod_{j=0}^\infty(1+q^{-j-\tfrac12})^{-1}$ in that theorem, since by
  \cite{shu2025quadraticspacesselmergroups}*{Propositions 2.18 and 2.19} that is the normalising
  constant that ensures that the resulting distribution is a probability distribution.
\end{proof} 

\section{Examples} \label{sec:examples}

In this section we give examples of abelian varieties that satisfy Condition \ref{cond:no_non_triv_subs}. For the remainder of the section, we denote by $\Gamma\leq \End(A[2])$ the image of $\gamma\colon G_\Q\to \End(A[2])$. 

\subsection{Computing $\Gamma$}  \label{sec:comp_gamma}
In each of our examples, $A$ will be the (canonically principally polarised) Jacobian of a hyperelliptic curve with each of its Weierstrass points rational. In this case, we can compute the map $\gamma\colon G_\Q\to \End(A[2])$, hence the subgroup $\Gamma$, via the theory of explicit $2$-descent for hyperelliptic Jacobians as we now explain.

Let $g\geq 2$ and let $C:y^2=\prod_{i=1}^{2g+1}(x-a_i)$ be a genus $g$ hyperelliptic curve, with $a_i\in \Q$ distinct. Denote by $\infty$ the point at infinity on $C$ and write $A=\Jac(C)$ for the Jacobian of $C$. Let $P_i=[(a_i,0)]-[\infty]\in A(\Q)$. Then the elements $P_1,...,P_{2g+1}$ generate $A[2],$ subject to the single relation $\sum_{i=1}^{2g+1}P_i=0.$ Thus $A$ has full rational $2$-torsion, and the set $\mathcal{B}=\{P_1,...,P_{2g}\}$ is a basis for $A[2]$. For $\alpha \in \Q$ non-zero, write $\psi_\alpha\colon G_\Q\to \F_2$ for the quadratic (or trivial) character corresponding to $\Q(\sqrt{\alpha})/\Q.$

\begin{lemma} \label{lem:computing_gamma}
The homomorphism $G_\Q\to \End(A[2])$ sends $\sigma\in G_\Q$ to the endomorphism whose matrix with respect to the basis $\mathcal{B}$ has $(i,j)$-entry 
\[  \begin{cases} \sum_{\substack{l=1\\ l\neq i}}^{2g}\psi_{a_i-a_l}(\sigma)~~&~~i=j,\\ 
\psi_{a_j-a_i}(\sigma)+\psi_{a_j-a_{2g+1}}(\sigma)&i\neq j.\end{cases}\]
\end{lemma}

\begin{proof}
The $\F_2$-valued Weil pairing on $A[2]$ is characterised by 
\[e(P_i,P_j)=\begin{cases}1~~&~~i\neq j,\\0~~&~~i=j. \end{cases}\]
On the other hand, we have
\[
  e(\delta(P_i),P_j)=\begin{cases}\psi_{a_i-a_j}~~&~~i\neq j,\\ \sum_{\substack{m=1\\m\neq i}}^{2g+1}\psi_{a_i-a_m}  ~~&~~i=j. \end{cases}
\]
See e.g. \cite[Section 4]{MR1829626} for details. 
Recall  that  $\gamma\colon G_\Q\to \End(A[2])$ is defined by the formula
$\gamma(\sigma)(P)=\delta(P)(\sigma)$ for $\sigma \in G_\Q, P\in A[2].$ We thus see that the matrix of $\gamma(\sigma)$ with respect to the basis $\mathcal{B}$ has $(i,j)$-entry 
\[ \sum_{\substack{l=1\\ l\neq i}}^{2g}e(\delta(P_j)(\sigma),P_l)=\begin{cases} \sum_{\substack{l=1\\ l\neq i}}^{2g}\psi_{a_i-a_l}(\sigma)~~&~~i=j,\\ 
\psi_{a_j-a_i}(\sigma)+\psi_{a_j-a_{2g+1}}(\sigma)&i\neq j,\end{cases}\]
as desired.
\end{proof}

 
\subsection{The case $\dagger$ trivial} \label{ssec:dagger_triv_example}
 
%

A natural place to look for examples of abelian varieties satisfying Condition \ref{cond:no_non_triv_subs}  with $k=\mathbb{F}_4$ is that of Jacobians of genus $2$ curves with real multiplication. When writing this paper, however, we were unable to find in the literature a convenient supply of such curves  with all Weierstrass points rational. The appendix to this paper, written by Sam Frengley, addresses this in the case of real multiplication by the ring of integers of $\mathbb{Q}(\sqrt{d})$, for $d\in \{2,3,5,13,17\}$. Since we require $2$ to be inert in $\mathbb{Q}(\sqrt{d})$, this restricts us to $d=5,13.$ We detail an example in the case $d=5$. 
 
Specialising to $u=2$ and $v=-5$ in the formula for $f_5(x)$ given in Section A.$5$  leads to the genus $2$ curve 
\[C:y^2=x(x-1)(x-\tfrac{4}{3})(x-\tfrac{5}{9})(x-\tfrac{7}{12}).\]

\begin{remark} \label{rmk:wil00b_change_var}
One checks that $C$ is isomorphic to the curve given by taking $A=15$ and $B=199/4$ in \cite[Proposition 1]{W_EMFCOG2WRMB5}. Explicitly, the change of variables $X=\frac{3(1-x)}{3x-2}, ~Y=\frac{27y}{(3x-2)^3}$ results in the curve given by setting $A=15$ and $B=199/4$ in \cite[Equation (5)]{W_EMFCOG2WRMB5}.  We can thus see directly from that result that the $\mathbb{Q}$-endomorphism ring of its Jacobian contains $\mathbb{Z}[\tfrac{1+\sqrt{5}}{2}]$.
\end{remark}

\begin{lemma} \label{lem:dagger_triv_ex}
The Jacobian $A$ of $C$ has endomorphism ring $\cO=\Z[\tfrac{1+\sqrt{5}}{2}]$, we have $k=\F_4$, and $\dagger$ is trivial. Moreover,  Condition \ref{cond:no_non_triv_subs} is satisfied.
    \end{lemma}
 
\begin{proof}
Let $\mathcal{B}$ be the basis for $A[2]$ described in Section \ref{sec:comp_gamma}. Using Lemma \ref{lem:computing_gamma} we compute that, with respect to this basis, $\gamma$ is given by the matrix
\[\left(\begin{array}{cccc}
\psi_{-15} & \psi_{15} &0&\psi_{-5}\\
\psi_{21} & \psi_{-3}& 0&0\\ 
\psi_{7}& \psi_{-5}& \psi_{7}
& \psi_7 \\
\psi_{105}& \psi_{15}& \psi_{21}& \psi_{35}\end{array}\right).\]

Using this description of $\gamma$, one computes that $\End_{\Gamma}(A[2])$ consists of the matrices $0,I,N, I+N,$ where $I$ is the identity matrix and $N$ is the matrix  
\[\left(\begin{array}{cccc}
 0&0   &1&1 \\
 1 &1  & 0 & 1\\ 
1 &1  &0  
&   0\\
0 &1  & 1&1  \end{array}\right),\]
whose minimal polynomial is $t^2+t+1.$ In particular, $\End_\Gamma(A[2])$ is a field isomorphic to $\F_4.$
We know that $\cO\subseteq \End(A)$  and since $\cO$ is the ring of integers of its field of fractions, we deduce that the natural map $\F_4\cong \cO/2\cO\to \End(A)/2\End(A)$ is injective. Since the natural map $\End(A)/2\End(A)\to \End(A[2])$ is also injective and has image contained in $\End_\Gamma(A[2])\cong \F_4,$ we deduce that $\cO/2\cO\to \End(A)/2\End(A)$ is an isomorphism. In particular, $\cO$ and $\End(A)$ are free $\Z$-modules of the same rank. Again using that $\cO$ is integrally closed, we deduce that $\End(A)=\cO.$ Consequently, we have $k=\F_4$ and, as already shown, the map $k\to \End_\Gamma(A[2])$ is an isomorphism. Since the unique positive involution on $\Q(\sqrt{5})$ is the identity, we see that $\dagger$ is trivial. 

Finally, we show that $A[2]$ has no proper non-trivial subgroups invariant under $\gamma(G_\Q).$ Let $R$ be the subring of  $\End_{k}(A[2])$ generated by $\Gamma$. Having fixed the $\F_2$-basis $\mathcal{B}$ for $A[2]$, we identify $A[2]$ with $\F_2^4$. Since we have $k=\End_{\Gamma}(A[2])$, all elements of $\Gamma$ (hence also of $R$) are $k$-linear. In fact, one sees that, for $\sigma \in G_\Q$, the matrix of the $k$-endomorphism $\gamma(\sigma)$ of $A[2]$ with respect to the $k$-basis $(1,0,0,0)^T, (0,1,0,1)^T$, is
\[\left(\begin{array}{cc}
 \psi_{-21}(\sigma)+\psi_5(\sigma)N&\psi_{-15}(\sigma)+\psi_{-7}(\sigma)N    \\
 \psi_{105}(\sigma)+\psi_{35}(\sigma)N &\psi_{21}(\sigma)+\psi_5(\sigma)N  \end{array}\right).\]
 If we take $\sigma$ such that $\psi_{7}(\sigma)=1=\psi_{-1}(\sigma),$ and $\psi_3(\sigma)=0=\psi_5(\sigma),$ and $\tau$ such that $\psi_{-1}(\tau)=1=\psi_3(\tau),$ $\psi_{5}(\tau)=0=\psi_{7}(\tau),$ we find 
 \[\gamma(\sigma)=\left(\begin{array}{cc}
0&1   \\
 1+N &1 \end{array}\right) \quad \textup{ and }\quad \gamma(\tau)=\left(\begin{array}{cc}
0&N   \\
 1 &1 \end{array}\right).\]
 Finally, taking $\rho$ such that $\psi_{-1}(\rho)=\psi_3(\rho)=\psi_5(\rho)=\psi_7(\rho)=1$ we find
 \[\gamma(\rho)=\left(\begin{array}{cc}
1+N&1   \\
 1 &N \end{array}\right).\]
 One then has $\gamma(\sigma)\gamma(\tau)+\gamma(\rho)=\left(\begin{array}{cc}
N&0   \\
0 &N \end{array}\right)\in R.$
Since $N$ generates $k$ over $\F_2$ this shows that $R$ is a $k$-algebra. The $4$ matrices $\gamma(\sigma),$ $\gamma(\tau),$ $\gamma(\rho)$ and $\gamma(\sigma)\gamma(\tau)+\gamma(\rho)$ are readily checked to be $k$-linearly independent, hence we have $R=M_2(k).$ Thus, $R^{\times}$ acts transitively on $A[2]\setminus\{0\},$ hence there are no non-trivial $\F_2$-subspaces of $A[2]$ stable under $\Gamma$. 
\end{proof}

\subsection{The case $\dagger$ non-trivial}
We now construct an example where $\cO=\Z[\zeta_3]$ and $\dagger$ is non-trivial.

Consider the M\"obius transformation $\mu(x)=\frac{1}{1-x}.$ This has order $3$, cyclically permuting $0,1,\infty$. The orbit of   $\lambda \in \Q$ is $\lambda, \frac{1}{1-\lambda}, \frac{\lambda-1}{\lambda}.$

Let $\lambda \in \Q\setminus \{0,1\}$ and consider the genus $2$ hyperelliptic curve 
\[C_\lambda:y^2=x(x-1)(x-\lambda)(x-\tfrac{1}{1-\lambda})(x-\tfrac{\lambda -1}{\lambda}).\]
The branch locus of the $x$-coordinate map $C_\lambda \to \bP^1$ is invariant under the action of $\mu$ and one sees that $C_\lambda$ has the order $3$ automorphism $\sigma\colon (x,y)\mapsto (\tfrac{1}{1-x},\frac{y}{(x-1)^3}).$
This induces an automorphism $\sigma_*$ of order $3$ on $J_\lambda=\Jac(C_\lambda)$ which is (necessarily, since it comes from an automorphism of the curve) inverted by the Rosati involution. Moreover, with respect to the standard basis $\tfrac{dx}{y},~\tfrac{xdx}{y}$ for $H^0(C_\lambda,\Omega^1_{C_\lambda/\Q}),$ one computes that $\sigma$ acts as the matrix  
\[\left(\begin{array}{cc}
-1 & -1 \\
1 & 0\\
\end{array}\right).\]
Since this has minimal polynomial $t^2+t+1$, we see that $J_\lambda$ has $\Z[\zeta_3]$ inside its endomorphism ring, with the Rosati involution acting as complex conjugation.  

\begin{lemma} \label{lem:dagger_non_triv}
Let $\lambda \in \Q$ be such that the classes $-1$, $\lambda$, $\lambda-1$, $\lambda^2-\lambda +1$ are linearly independent in $\Q^{\times}/\Q^{\times 2}.$ Write $A=J_\lambda$. Then $A$ has endomorphism ring $\cO=\Z[\zeta_3],$ $k=\F_4$, $\dagger$ is the unique non-trivial field automorphism of $k$, and Condition \ref{cond:no_non_triv_subs} is satisfied.
\end{lemma}

\begin{proof}
Let $\mathcal{B}$ be the basis for $A[2]$ described in Section \ref{sec:comp_gamma}. Using Lemma \ref{lem:computing_gamma} we compute that, with respect to this basis, $\gamma$ is the homomorphism
\[\left(\begin{array}{cccc}
\psi_{\lambda(\lambda-1)} & \psi_\lambda &\psi_{\lambda^2-\lambda+1}&\psi_{\lambda(\lambda^2-\lambda+1)}\\
\psi_{\lambda(\lambda-1)} & \psi_{-\lambda}& \psi_{\lambda(\lambda-1)(\lambda^2-\lambda+1)}&\psi_{\lambda^2-\lambda+1}\\ 
\psi_{\lambda-1}& \psi_{-\lambda(\lambda-1)}& \psi_{\lambda(\lambda^2-\lambda+1)}
& \psi_\lambda \\
\psi_{-\lambda}& \psi_{\lambda-1}& \psi_{\lambda(\lambda-1)}& \psi_{-\lambda(\lambda-1)(\lambda^2-\lambda+1)}\end{array}\right).\]
Since the classes $-1,\lambda, \lambda-1,\lambda^2-\lambda+1$ in $\Q^{\times}/\Q^{\times 2}$ are assumed to be linearly independent, we see that  $\Q(A[4])=\Q(\sqrt{-1},\sqrt{\lambda},\sqrt{\lambda-1},\sqrt{\lambda^2-\lambda+1})$ has degree $16$ over $\Q$ and Galois group $(\Z/2\Z)^4$. Taking generators for this Galois group and computing their image under $\gamma$ gives a generating set for $\Gamma$, from which one computes that $\End_{\Gamma}(A[2])$ consists (with respect to the basis $\mathcal{B}$ above) of the matrices $0,I,M, I+M,$ where $I$ is the identity matrix and $M$ is the matrix  
\[\left(\begin{array}{cccc}
 1&1   &1 &0 \\
 1 &0  & 0 & 1\\ 
0 &0  &0  
&   1\\
0 &0  & 1&1  \end{array}\right).\]
Note that $M$ is the reduction modulo $2$ of the automorphism $\sigma_*$ of $A=J_\lambda$. Writing $\cO=\Z[\zeta_3]$, we deduce that the natural maps
\[\cO/2\cO\to \End(A)/2\End(A)\to \End_{\Gamma}(A[2])\]
are both isomorphisms. As in the proof of Lemma \ref{lem:dagger_triv_ex}, this implies that $\End(A)=\cO.$ Thus, we have $k=\F_4$. As above, the Rosati involution acts as complex conjugation on $\cO$, hence induces the unique non-trivial field automorphism on $k=\cO/2\cO.$ We have already shown that the map $k=\cO/2\cO\to \End_{\Gamma}(A[2])$ is an isomorphism. 

Finally, we show that $A[2]$ has no proper non-trivial $\Gamma$-invariant subspaces. If $\sigma\in G_\Q$ is such that $\psi_{\lambda^2-\lambda+1}(\sigma)=1$, $\psi_{\lambda}(\sigma)=1$, $\psi_{\lambda-1}(\sigma)=0$, and $\psi_{-1}(\sigma)=1$, then we have $\gamma(\sigma)=M$. Since $M$ generates $k$ over $\F_2$, we see that every $\Gamma$-invariant subspace of $A[2]$ must in fact be a $k$-vector subspace. Note that $\dim_{k}A[2]=2$. It is easy to check that none of the five $k$-lines in $A[2]$ are invariant under $\Gamma$, completing the proof. 
\end{proof}

\begin{example}
Taking $\lambda=3$, we have $\lambda -1=2$ and $\lambda^2-\lambda +1=7$. The classes $-1$, $2$, $3$, $7$ are linearly independent in $\Q^{\times}/\Q^{\times 2},$ hence the Jacobian $A$ of the genus $2$ curve 
\[y^2=x(x-1)(x-3)(x+\tfrac{1}{2})(x-\tfrac{2}{3})\]
satisfies the conclusion of Lemma \ref{lem:dagger_non_triv}. 
\end{example}

\section{Application to Kummer varieties} \label{sec:Kumm_Var}
In this section we give applications of our main result to the existence of rational points on Kummer varieties. In particular, we prove Theorem \ref{thm:2-covering_intro} and Corollary \ref{main_kummer_cor_intro}. We take the notation from Section \ref{ssec:kummer_vars_points}. In particular, $A$ is a principally polarised abelian variety with full rational $2$-torsion, satisfying Assumption \ref{ass:k}. As in Section \ref{ssec:kummer_vars_points}, we fix a non-zero class $\zeta\in H^1(\Q,A[2])$.  We let $L/\Q$ be the smallest field extension trivialising $\zeta$, and assume that the set $\Sigma$ contains all places that are ramified in $L$.



\begin{theorem}\label{thm:propn_zeta_generates_sel}
   Assume that Conditions \ref{cond:weak_no_non_triv_subs_intro} and \ref{cond:Kummer_intro} are satisfied (with respect to $L/\Q$). Then there exists a positive constant $c$ such that we have
    \[
        \#\{d\in \Z : d\text{ squarefree, } |d|<X, \Sel_2(A_d/\Q) = \langle\zeta,\delta_d(A_d[2])\rangle_k\} \sim cX(\log X)^{\frac{1}{[L:\Q]}-1}.
    \]
\end{theorem}
\begin{proof}
  The proof is identical to that of \cite{bartelmorgan2025}*{Theorem 7.4}, with $\F_2$-dimension replaced by $k$-dimension throughout, and with \cite{bartelmorgan2025}*{Theorem 1.1} replaced by Theorem \ref{thm:main_body}.
\end{proof}

Let $Y_\zeta$ be the $2$-covering of $A$ corresponding to $\zeta$, and for each squarefree integer $d$, let $Y_{\zeta,d}$ be the quadratic twist of $Y_{\zeta}$ by $d$. 

\begin{corollary}[=Theorem \ref{thm:2-covering_intro}]\label{cor:soluble_2coverings_0} 
 Assume that Conditions \ref{cond:weak_no_non_triv_subs_intro} and \ref{cond:Kummer_intro} are satisfied. Then we have
  \[
    \#\{d\in \Z : d\text{ squarefree, } |d|<X, Y_{\zeta,d}(\bA_\Q)^{\Br(Y_{\zeta,d})}\neq \emptyset\} \asymp X(\log X)^{\frac{1}{[L:\Q]}-1}.
  \]
  Moreover, when squarefree integers $d$ for which $Y_{\zeta,d}$ is everywhere locally soluble are ordered by $|d|$, a positive proportion satisfy $Y_{\zeta,d}(\bA_{\Q})^{\Br(Y_{\zeta,d})}\neq \emptyset$.
\end{corollary}

\begin{proof}
First we estimate the number of squarefree integers $d$ for which $Y_{\zeta,d}$ is everywhere locally soluble. By assumption, for all places $v\not\in \Sigma$ we have $\zeta\in H^1_{\ur}(\Q_v,A[2])=\im(\delta_v)$, where $H^1_{\ur}$ denotes the group of unramified classes. If $d$ is a squarefree integer with a prime divisor $p\not\in\Sigma$ such that one has $Y_{\zeta,d}(\Q_p)\neq \emptyset$, then we also have $\zeta\in \im\delta_{d,p}$. But by \cite{MR3519097}*{Lemma 4.3}, for all such $p$ we have $\im\delta_p\cap \im\delta_{d,p}=0$, so that all such $p$ must split completely in $L/\Q$. It therefore follows from \cite{MR434996}*{Th\'eor\`eme 2.3} that we have
\[
    \#\{d\in \Z: d\text{ squarefree, }|d|<X,Y_{\zeta,d}(\bA_{\Q})\neq \emptyset\} = O(X(\log X)^{\frac{1}{[L:\Q]}-1}).
\]

Let $d$ be a squarefree integer such that $\Sel_2(A_d/\Q) = \langle\zeta,\delta_d(A_d[2])\rangle_k$. We claim that we have $Y_{\zeta,d}(\bA_{\Q})^{\Br(Y_{\zeta,d})}\neq \emptyset$. Once we have established this, the result is an immediate consequence of Theorem \ref{thm:propn_zeta_generates_sel}. 

Denote by $\sha(A_d/\Q)_{/\div}$ the quotient of the Shafarevich--Tate group of $A_d$ by its maximal divisible subgroup. 
By \cite{MR2915483}*{Proposition 3.6(a)}, the principal polarisation on $A_d$ is induced by a rational symmetric line bundle. 
Hence, \cite{shu2025quadraticspacesselmergroups}*{Proposition 6.1(2)} implies that $\dim_k\sha(A_d/\Q)_{/\div}[2]$ is even (this uses that $\dagger$ is the identity). On the other hand, the natural map $\Sel_2(A_d/\Q)\to\sha(A_d/\Q)_{/\div}[2] $ is  surjective and its kernel contains $\delta_d(A_d[2])$. Consequently, we have $$\dim_k\sha(A_d/\Q)_{/\div}[2]\leq 1,$$
whence we conclude that $\dim_k\sha(A_d/\Q)_{/\div}[2]=0$. In particular, the image of $\zeta$ in $\sha(A_d/\Q)$ lies in  the maximal divisible subgroup, hence is in the kernel of the Cassels--Tate pairing. We deduce from  \cite[Proposition 18]{MR4095422} that, in the notation of that result, we have $Y_{\zeta,d}(\bA_{\Q})^{\Br_{1/2}}\neq \emptyset $.  \cite[Theorem 2]{MR4095422} then shows that $Y_{\zeta,d}(\bA_{\Q})^{\Br(Y_{\zeta,d})}\neq \emptyset$, as desired.
\end{proof}

\begin{corollary} \label{cor:soluble_2coverings} 
 Assume that Conditions \ref{cond:weak_no_non_triv_subs_intro} and \ref{cond:Kummer_intro} are satisfied. Further, assume that the $2$-primary parts of the Shafarevich--Tate groups of all quadratic twists of $A$ are finite. Then we have
  \[
    \#\{d\in \Z : d\text{ squarefree, } |d|<X, Y_{\zeta,d}(\Q)\neq \emptyset\} \asymp X(\log X)^{\frac{1}{[L:\Q]}-1}.
  \]
  Moreover, when squarefree integers $d$ for which $Y_{\zeta,d}$ is everywhere locally soluble are ordered by $|d|$, a positive proportion satisfy $Y_{\zeta,d}(\Q)\neq \emptyset$.
\end{corollary}
\begin{proof}
It is a well-known result of Manin \cite{Manin} that for an abelian variety $B$ with finite Shafarevich--Tate group, the Brauer--Manin obstruction explains all failures of the Hasse principle for $B$-torsors. In fact, from the proof of that result, one sees that to obtain the conclusion in the special case of $2$-coverings, one need only assume the finiteness of the $2$-primary part of the Shafarevich--Tate group. In light of this, the result follows from Corollary \ref{cor:soluble_2coverings_0}. 
\end{proof}

\begin{proof}[Proof of Corollary \ref{main_kummer_cor_intro}]
In light of the discussion preceding the statement of Corollary \ref{main_kummer_cor_intro}, this is an immediate consequence of Corollary \ref{cor:soluble_2coverings}.
\end{proof}


\newpage

\appendix

\section{Some Hilbert modular surfaces of full level \texorpdfstring{$2$}{2}}
\label{sec:hilb-modul-surf-52}

\medskip

\begin{center}
    by Sam Frengley
\end{center} 

\medskip

In this appendix, we give explicit (birational) models for the Hilbert modular surfaces of discriminant $5$, $8$, $12$, $13$, and $17$ with full level $2$ structure.
Models without level structure are known for every fundamental discriminant $D \leq 100$ by work of Elkies--Kumar~\cite{EK_K3SAEFHMS} (cf.~\cite[Section~7]{CM_MFRG2CWRMFD5} and \cite[Section~8]{CFM_FMFG2CWRM} for a summary of other known families with $D = 5, 8, 12$).

With full level $2$ structure, models (of the corresponding Humbert surfaces) are given for $D \leq 20$ and $D = 24$ by Gruenewald~\cite{G_CHSAA} as (singular) surfaces in $\bA^3$.
However these models have high degree  and it is not clear to us how to give simple parametrisations (for $D = 5$, $8$, $12$, $13$, and $17$ the degrees are $8$, $8$, $16$, $40$, and $48$ respectively~\cite[Table~2]{G_CHSAA}).
For $D = 5$, $8$, and $17$ models are given in~\cite[Chapter~VIII]{vdG_HMS} and it is likely that parametrisations similar to \Cref{thm:YD2} can be extracted from these results (when $D = 5$ this is essentially carried out in~\cite[Section~5]{W_EMFCOG2WRMB5}).

\subsection{Hilbert modular surfaces}
\label{sec:hilb-modul-surf-defn}
Let $K/\QQ$ be a real quadratic field of discriminant $D$ and let $\cO$ be the ring of integers of $K$.
Let $N \geq 1$ be an integer and let $\charzero$ be a field of characteristic $0$.
For a principally polarised (p.p.) abelian surface $A/\charzero$ we write $x \mapsto x^\dagger$ for the Rosati involution on $\End_{\charzero}(A)$.

A \emph{full (symplectic) level $N$-structure (over $\charzero$)} on a p.p. abelian surface $A/\charzero$ is a $G_\charzero$-equivariant isomorphism of symplectic abelian groups $\alpha \colon A[N] \cong (\ZZ/N\ZZ \times \mu_N)^2$ where $A[N]$ is equipped with the $N$-Weil pairing and $(\ZZ/N\ZZ \times \mu_N)^2$ is equipped with the natural alternating pairing $\langle \cdot, \cdot \rangle$ such that for $x = (a_1, \zeta_1, a_2, \zeta_2)$ and $y = (b_1, \xi_1, b_2, \xi_2)$ we have 
\[
  \langle x, y \rangle = \xi_1^{a_1} \xi_2^{a_2} \zeta_1^{-b_1} \zeta_2^{-b_2}.
\]
We write $\cA_2(N)/\QQ$ for the Siegel modular threefold with full level $N$ structure.
That is, $\cA_2(N)$ is the (coarse) moduli space parametrising pairs $(A, \alpha)$ where $A$ is a p.p. abelian surface and $\alpha \colon A[N] \cong (\ZZ/N\ZZ \times \mu_N)^2$ is a full level $N$ structure.
We write $\cA_2 = \cA_2(1)$. 

A p.p. abelian surface with \emph{real multiplication} (RM) by $\cO$ (over $\charzero$) is a pair $(A, \iota)$ where $A/\charzero$ is a p.p. abelian surface and $\iota \colon \cO \hookrightarrow \End_\charzero(A)$ is an injective homomorphism such that for all $x \in \cO$ we have $\iota(x) = \iota(x)^\dagger$.
We write $\hilb{D}{N} / \QQ$ for the \emph{Hilbert modular surface of discriminant $D$ and full level $N$}.
More precisely, $\hilb{D}{N}$ is the (coarse) moduli space which parametrises triples $(A, \iota, \alpha)$ where $(A, \iota)$ is a p.p. abelian surface with RM by $\cO$ and $\alpha \colon A[N] \cong (\ZZ/N\ZZ \times \mu_N)^2$ is a full level $N$ structure.

\begin{remark}
  Note that the Hilbert modular surface which we denote $\hilb{D}{1}$ is often written as $Y_{-}(D)$ (e.g., in~\cite{EK_K3SAEFHMS}). 
\end{remark}

Forgetting the choice of real multiplication $\iota$ defines a morphism $\hilb{D}{N} \to \cA_2(N)$ which is generically $2$-to-$1$.
We write $\humb{D}{N}$ for the image of this morphism.
The surface $\humb{D}{N}$ is known as the \emph{Humbert surface of discriminant $D$ and full level $N$}.

Note that the varieties $\hilb{D}{N}$ and $\humb{D}{N}$ are not irreducible if $N > 1$.
We write $\hilbirr{D}{N}$ for a geometrically irreducible component of $\hilb{D}{N}$ defined over $\QQ$. We write $\humbirr{D}{N}$ for its image in $\humb{D}{N}$.

Let $\Gamma(N) = \ker(\SL_2(\cO) \to \SL_2(\cO/N\cO))$ and let $\mathbb{H}$ and $\mathbb{H}^-$ denote the upper and lower half planes respectively.
Consider the action of $\SL_2(\cO)$ on $\mathbb{H} \times \mathbb{H}^-$ via $\gamma \cdot (z_1, z_2) = (\sigma_1(\gamma) \cdot z_1 , \sigma_2(\gamma) \cdot z_2)$ where $\sigma_1$ and $\sigma_2$ denote the two real embeddings of $K$ (and $\SL_2(\RR)$ acts on $\CC$ via M{\"o}bius transformations). 
By \cite[Theorems~1.22 and 1.28]{R_CDlEDMDHB} (cf. the discussion in \cite[p.~237]{vdG_HMS}) we have an isomorphism of complex analytic spaces
\begin{equation}
  \label{eq:complex-hilb}
  \hilbirr{D}{N}(\CC) \cong (\mathbb{H} \times \mathbb{H}^-) / \Gamma(N) .
\end{equation}

The main result of this appendix is the following theorem.

\begin{theorem}
  \label{thm:YD2}
  Let $D = 5$, $8$, $12$, $13$, or $17$.
  Then the surfaces $\humbirr{D}{2}$ and $\hilbirr{D}{2}$ are respectively birational to the surfaces $S_D$ and $\widetilde{S}_D$ given in Section~\ref{sec:surface-Sd}.
  Moreover, there exists a birational map $S_D \dashrightarrow \humbirr{D}{2}$ such that the p.p. abelian surface corresponding to the generic point on $\humbirr{D}{2}$ is isomorphic (up to quadratic twist) to the Jacobian of the genus $2$ curve given by the Weierstrass equation
  \[
    \cC_D : y^2 = f_D(x) 
  \]
  where $f_D(x) \in \QQ(S_D)[x]$ is the (quintic or sextic) polynomial given in Section~\ref{sec:polynomials-fd}.
\end{theorem}

\subsection{The irreducible components of \texorpdfstring{$\hilb{D}{2}$}{YD2} and \texorpdfstring{$\humb{D}{2}$}{HD2}}
\label{sec:irreds}
The surfaces $\hilb{D}{1}$ and $\humb{D}{1}$ are (geometrically) irreducible and the morphism $\hilb{D}{1} \to \humb{D}{1}$ has degree $2$. This is not always true for $N = 2$.

A result of Besser~\cite[Proposition 4.6]{B_EFOK3AQMKS} states that the number of irreducible components of $\humb{D}{2}$ is equal to
\[
  \begin{cases}
    15 & \text{if $4 \mid D$,} \\
    10 & \text{if $D \equiv 1 \pmod{8}$, and} \\
    6 & \text{if $D \equiv 5 \pmod{8}$.}
  \end{cases}
\]
From this we have the following.

\begin{lemma}
  \label{lemma:irred-comps}
  The morphism $\hilbirr{D}{2} \to \humbirr{D}{2}$ is birational if $D \equiv 1 \pmod{4}$ and has degree $2$ if $D \equiv 0 \pmod{4}$.
\end{lemma}

\begin{proof}
  By \cref{eq:complex-hilb} the degree of the morphism $\hilbirr{D}{2} \to \hilb{D}{1}$ is $| \SL_2(\cO / 2 \cO) |$ and thus the degree of the morphism $\hilbirr{D}{2} \to \humb{D}{1}$ is $2 \cdot | \SL_2(\cO / 2 \cO) |$.
  Now note that 
  \[
    \SL_2(\cO/2\cO) \cong
    \begin{cases}
      \SL_2(\mathbb{F}_2[\varepsilon]/(\varepsilon^2)) &\text{if $D \equiv 0 \pmod{4}$} \\
      \SL_2(\mathbb{F}_2)^2 &\text{if $D \equiv 1 \pmod{8}$, and} \\
      \SL_2(\mathbb{F}_4) &\text{if $D \equiv 5 \pmod{8}$} \\
    \end{cases}
  \]
  and thus
  \[
    2 \cdot | \SL_2(\cO/2\cO) | = 
    \begin{cases}
      96 & \text{if $4 \mid D$,} \\
      72 & \text{if $D \equiv 1 \pmod{8}$, and} \\
      120 & \text{if $D \equiv 5 \pmod{8}$.}
    \end{cases}
  \]
  The morphism $\cA_2(2) \to \cA_2$ has degree $| \mathrm{Sp}_4(\ZZ/2\ZZ) | = 720$.
  Moreover, $\mathrm{Sp}_4(\ZZ/2\ZZ)$ acts transitively on the components of $\humb{D}{2}$, thus by \cite[Proposition 4.6]{B_EFOK3AQMKS} the component $\humbirr{D}{2}$ admits a faithful action of a group of order 
  \[
    \begin{cases}
      48 & \text{if $4 \mid D$,} \\
      72 & \text{if $D \equiv 1 \pmod{8}$, and} \\
      120 & \text{if $D \equiv 5 \pmod{8}$}
    \end{cases}
  \]
  The surface $\humb{D}{1}$ is (birational to) the quotient of $\humbirr{D}{2}$ by this action (cf.~\cite[Proposition~6.2]{G_EAFHS}).
  The claim follows by comparing degrees in $\hilbirr{D}{2} \to \humbirr{D}{2} \to \humb{D}{1}$.
\end{proof}

\subsection{Proof of \texorpdfstring{\Cref{thm:YD2}}{Theorem A.2}}
\label{sec:proof-thm}

We begin by recalling several models of Hilbert modular and Humbert surfaces due to Elkies--Kumar~\cite{EK_K3SAEFHMS}.
We identify $\cA_2$ birationally with $\PP(1,2,3,5)$ with coordinates $I_2,I_4,I_6,I_{10}$ given by the \emph{Igusa--Clebsch invariants}. 

\begin{theorem}[{Elkies--Kumar~\cite{EK_K3SAEFHMS}}]
  \label{prop:elkies-kumar}
  For fundamental discriminants $D < 100$ the surface $\humb{D}{1}$ is birational to $\bA^2$ over $\QQ$.
  Moreover, there exists an isomorphism $\QQ(\humb{D}{1}) \cong \QQ(g,h)$ such that the birational map $\bA^2 \dashrightarrow \humb{D}{1} \subset \cA_2$ is given by $(g,h) \mapsto (\cI_2, \cI_4, \cI_6, \cI_{10})$ with the rational functions $\cI_{2i} \in \QQ(g,h)$ given in \cite[\texttt{equations.m}]{ELECTRONIC}.
  In these coordinates $\QQ(\hilb{D}{1})$ is isomorphic to $\QQ(g,h)(\sqrt{\lambda_D})$ where $\lambda_D \in \QQ(g,h)$ is given in \cite[\texttt{equations.m}]{ELECTRONIC}.
\end{theorem}

The following convenient lemma gives an explicit presentation for the extension of function fields $\QQ(\cA_2(2)) / \QQ(\cA_2)$ and follows from work of Gruenewald~\cite[Section~6]{G_EAFHS}.
Define invariants
\begin{equation*}
  s_2 = 3 I_4,\qquad s_3 = \tfrac{3}{2} (I_2 I_4 - 3 I_6), \qquad  s_5 = \tfrac{15}{8}(I_2 I_4^2 - 3 I_4 I_6 + 648 I_{10}),
\end{equation*}
\begin{equation*}
  s_6 = \tfrac{3}{16}(2I_2^2I_4^2 + 9 I_4^3 - 12 I_2 I_4 I_6 + 18 I_6^2 + 972 I_2 I_{10} ).
\end{equation*}
We have the following.

\begin{lemma}
  \label{lemma:satake-sextic}
  Let
  \[
    \varphi(x) = x^6 - \frac{s_2}{2} x^4 - \frac{s_3}{3} x^3 + \frac{s_2^2}{16} x^2 + \left(\frac{s_2s_3}{6} - \frac{s_5}{5} \right)x
    + \left(\frac{s_2^3}{96} + \frac{s_3^2}{18} - \frac{s_6}{6}\right)
  \]
  and let $G(x) = (s_2/s_3)^6 \varphi(s_3x / s_2)$.
  Then $G(x) \in \QQ(\cA_2)[x]$ and the field $\QQ(\cA_2(2))$ is isomorphic to the splitting field of $G(x)$.
\end{lemma}

\begin{proof}
  This follows from \cite[Lemma~6.1]{G_EAFHS} noting the formulae in \cite[p.~55]{G_EAFHS}.
\end{proof}

We now have the following proposition which allows us to identify the field $\QQ(\humbirr{D}{2})$ from the coordinates $(g,h)$ on $\humb{D}{1}$ given in \Cref{prop:elkies-kumar}.

\begin{proposition}
  \label{prop:mark-weier}
  For each $D = 5$, $8$, $12$, $13$ and $17$ identify $\QQ(\humb{D}{1}) \cong \QQ(g,h)$ by \Cref{prop:elkies-kumar}.
  Then $\QQ(\humbirr{D}{2})$ is isomorphic to the splitting field of the polynomial $F_D(x) \in \QQ(g,h)[x]$ given by
  \begin{align*}
    F_5(x) =&\, 2x^5 - 3g x^4 - 4hx^2 + 8h^2, \\
    F_8(x) =&\, (x^2 - gh)(x^4 + 2x^3 + (2g + 1) x^2 - gh), \\
    F_{12}(x) =&\, (x^2 - g(h + 1))(x^4 - 2gx^2 + 4g^2 x - g^2(h + 1)(h - 1) ), \\
    F_{13}(x) =&\, 2x^5 - (2g - 1)x^4 + 2gh x^3 + 2ghx^2 + g^2h^2, \\
    F_{17}(x) =&\, 4 x^6 - 8 x^5 + 4(g + 2) x^4 - 4(g + 1)x^3 + (g^2 + 2 g - 4 h + 1) x^2 + 4hx - h.
  \end{align*}
\end{proposition}

\begin{proof}
  Let $G_D(x)$ be the polynomial obtained by specialising the polynomial $G(x)$ from \Cref{lemma:satake-sextic} to the Igusa--Clebsch invariants $(I_2,I_4,I_6,I_{10}) = (\cI_2,\cI_4,\cI_6,\cI_{10})$ from \Cref{prop:elkies-kumar}. 
  In \cite[\texttt{A-6-prop.m}]{ELECTRONIC} we check with \textsc{Magma}~\cite{MAGMA} that, for each $D = 8$, $12$, and $17$, the {\'e}tale algebras $\QQ(g,h)[x]/(F_D(x))$ and $\QQ(g,h)[x]/(G_D(x))$ are isomorphic.
  Similarly in \cite[\texttt{A-6-prop.m}]{ELECTRONIC} we check that, for $D = 5, 13$, the polynomial $G_D(x)$ factors as a product of a linear and quintic polynomial, and that the quintic factor defines the same field extension of $\QQ(g,h)$ as $F_D(x)$.
  Thus in each case the splitting fields of $F_D(x)$ and $G_D(x)$ are isomorphic.
  The claim follows from \Cref{lemma:satake-sextic}.
\end{proof}

Equipped with \Cref{prop:elkies-kumar} and \Cref{prop:mark-weier} we are now able to prove \Cref{thm:YD2}. 

\begin{proof}[Proof of \Cref{thm:YD2}]
  We have an inclusion of function fields $\QQ(\humb{D}{1}) \cong \QQ(g,h) \subset \QQ(S_D)$ (which we record in \cite[\texttt{A-2-thm\_D.m}]{ELECTRONIC}) such that the Igusa--Clebsch invariants of $\cC_D$ are equal to the rational functions $[\cI_2 : \cI_4 : \cI_6 : \cI_{10}]$ from \Cref{prop:elkies-kumar} as points in weighted projective space $\PP(1,2,3,5)$.

  In \cite[\texttt{A-2-thm\_D.m}]{ELECTRONIC} we provide \textsc{Magma}~\cite{MAGMA} code to verify an isomorphism between $\QQ(S_D)$ and the splitting field of the polynomial $F_D(x) \in \QQ(g,h)[x]$ given in \Cref{prop:mark-weier}.
  It follows from \Cref{prop:mark-weier} that there exists a birational map $S_D \dashrightarrow \humbirr{D}{2}$.

  When $D = 8,12$ the morphism $\hilbirr{D}{2} \to \humbirr{D}{2}$ has degree $2$ and the corresponding extension of function fields $\QQ(\widetilde{S}_D) / \QQ(S_D)$ is given by $\QQ(S_D)(\sqrt{\lambda_D})$ where $\lambda_D \in \QQ(\humb{D}{1})$ is given in \Cref{prop:elkies-kumar}.
\end{proof}

\begin{remark}
  When $D = 13$ we check equality of Igusa--Clebsch invariants in two steps.
  We first factor the extension $\QQ(S_D)/\QQ(g,h)$ through a degree $6$ extension $\QQ(g,h) \subset \QQ(a,b) \subset \QQ(S_D)$ (see \Cref{rmk:13-futher-info}).
  We then check that the generic curve $y^2 = f_{13}(x)$ is isomorphic to (a quadratic twist of) an explicit hyperelliptic curve $y^2 = g_{13}(x)$ over $\QQ(a,b)$ by comparing the invariants of weights $12, 18, 24, 30$ given in \cite[Section~3.1]{CCR_ASWF3T}.
  Finally we check that the Igusa--Clebsch invariants of the curve $y^2 = g_{13}(x)$ are equal to $[\cI_2 : \cI_4 : \cI_6 : \cI_{10}]$.
\end{remark}

\begin{remark}
  When $D = 5$ we use a theorem of Mestre and Wilson \cite{M_FDCHAMR,W_EMFCOG2WRMB5} to simplify the proof of~\Cref{thm:YD2}.
  They give a rational parametrisation of an intermediate surface in the cover $\hilbirr{5}{2} \to \hilb{5}{1}$ (the surface parametrising Jacobians with RM by the order of discriminant $5$ and a rational Weierstrass point), together with the Weierstrass equation for the generic genus $2$ curve.
  Note that this is related to the parametrisation in \Cref{prop:elkies-kumar} by Cowan--Martin~\cite[Section~7.1]{CM_MFRG2CWRMFD5}.
\end{remark}

\begin{remark}
  \Cref{thm:YD2} has a less involved proof when $D = 5$ and $8$.
  With computer algebra we check that the image of the rational map $\bA^2 \dashrightarrow \bA^3$ given by $(u,v) \mapsto (e_1, e_2, e_3)$ (with $e_1, e_2, e_3 \in \QQ(u,v)$ given in \Cref{sec:polynomials-fd}) is equal to the surface computed by Gruenewald~\cite[Section~5]{G_CHSAA}.
  We check with the \textsc{Magma}~\cite{MAGMA} function \texttt{IsInvertible} that this rational map is birational.
\end{remark}

\subsubsection{Constructing the surfaces \texorpdfstring{$S_D$}{SD}}
\label{sec:constr-surf-s_d}
We briefly remark on the method used to compute both the birational models $S_D$ for $\humbirr{D}{2}$ in \Cref{thm:YD2} and the polynomials $F_D(x)$ in \Cref{prop:mark-weier}.
Our general strategy is to use ``minimisation algorithms'' over rational function fields $\QQ(a,b)$ described in \cite[Section~2.5]{F_thesis} and \cite[Section~5]{CFM_FMFG2CWRM}.  

Firstly, the polynomials $F_D(x)$ in \Cref{prop:mark-weier} are significantly simpler than the specialisations $G_D(x)$ of the polynomial $G(x)$ in \Cref{lemma:satake-sextic}.
Note that $F_8(x)$, $F_{12}(x)$ and $F_{17}(x)$ factor as products of polynomials of degree at most $4$ (the polynomial $F_{17}(x)$ factors as a product of cubic polynomials over $\QQ(g,h)(\sqrt{h})$ cf.~\cite[Proposition~6.2]{G_EAFHS} and \cite{G_CHSAA}).
For quadratic, cubic, and quartic polynomials we follow the minimisation algorithms described in \cite[Section~2.5]{F_thesis} (a similar strategy is taken in \cite[Section~5]{CFM_FMFG2CWRM}).  
For the quintic polynomials $F_{5}(x)$ and $F_{13}(x)$ we adapt the algorithm from~\cite[Section~4.2]{FV_TBOQCOP1} based on \cite{B_HCLIVTPOQR} and \cite[Section~4.2]{B_TGSATDOSVOIP}.

To compute the surfaces $S_D$ in \Cref{thm:YD2} we parametrise rational intermediate surfaces
\[
  \humbirr{D}{2} \dashrightarrow X_k \dashrightarrow \cdots \dashrightarrow X_1 \dashrightarrow \humb{D}{1}
\]
whose function fields are subfields of the splitting field of $F_D(x)$ (which by \Cref{prop:mark-weier} is isomorphic to $\QQ(\humbirr{D}{2})$).
Note that the extensions of function fields $\QQ(X_{i}) / \QQ(X_{i-1})$ are given by adjoining roots of resolvents of the polynomials $F_{D}(x)$ (and its factors). 
For each $D = 5$, $12$, and $17$ the extensions $\QQ(X_{i}) / \QQ(X_{i-1})$ have degree $\leq 5$ and we simplify the equations as described above.
When $D = 13$ to compute the Weierstrass equation in \Cref{thm:YD2} it was convenient to take $\QQ(X_1)$ to be the sextic resolvent field of $F_{13}(x)$ (see \cite[Section~5]{B_HCLIVTPOQR}).
We simplify the equations for this field extension by adapting the methods from \cite{FL_CSCFROFRFMFS} and \cite[Lemma~4.23]{R_CDOGOC}.

To simplify birational parametrisations $\QQ(X_i) \cong \QQ(a,b)$ at each step, we applied repeated Cremona transformations centred on singular points of the discriminant of $F_{D}(x)$, as described in \cite[Section~5.1]{F_O12COEC}.
After attaining a model for $S_D$, the Weierstrass equations in \Cref{thm:YD2} are computed from \cite[Theorem~1.1]{CFM_FMFG2CWRM}.

\begin{remark}
  \label{rmk:13-futher-info}
  The case $D = 13$ is by far the most involved, owing to the need to minimise a sextic algebra over $\QQ(g,h)$, as we now describe. 
  
  Let $\hilbwei{13}$ be (an irreducible component of) the (coarse) moduli space whose $\charzero$ points parametrises triples $(C, \iota, P)$ where $C/\charzero$ is a genus $2$ curve, $\iota$ is a choice of RM by the ring of integers of $\QQ(\sqrt{13})$, and $P \in C(\charzero)$ is a Weierstrass point.
  Write $\humbwei{13}$ for the corresponding Humbert surface, i.e., the quotient of $\hilbwei{13}$ by the involution $(C, \iota, P) \mapsto (C, \iota \circ \sigma, P)$ where $\sigma$ is the nontrivial element of $\mathrm{Gal}(\QQ(\sqrt{13}) / \QQ)$.

  To find the Weierstrass equation $y^2 = f_{13}(x)$ we computed a rational parametrisation $\QQ(\humbwei{13}) \cong \QQ(a,b)$ and a Weierstrass equation $y^2 = g_{13}(x)$ for the generic genus $2$ curve over $\humbwei{13}$ where $g_{13}(x) \in \QQ(a,b)[x]$ is a quintic polynomial.
  The forgetful map $\hilb{13}{2} \to \humbwei{13}$ is recorded in \cite[\texttt{equations.m}]{ELECTRONIC} (this map was simplified significantly by an LLM, see the transcript~\cite[\texttt{llm-transcript}]{ELECTRONIC}).
\end{remark}

\subsection{The surfaces \texorpdfstring{$\widetilde{S}_D$ and $S_D$}{SD and SD}}
\label{sec:surface-Sd}
\hfill

\vspace{4mm}
\noindent \ul{The case $D = 5$:}\; By \Cref{lemma:irred-comps} the map $\hilbirr{5}{2} \to \humbirr{5}{2}$ is birational.
We define the surfaces $\widetilde{S}_5 = S_5 = \bA^2$.

\vspace{4mm}
\noindent \ul{The case $D = 8$:}\; By \Cref{lemma:irred-comps} the map $\hilbirr{8}{2} \to \humbirr{8}{2}$ has degree $2$.
We define $S_8 = \bA^2$ and define $\widetilde{S}_8$ to be cut out by the equation
\[
  z^2 = ( u - 1 ) ( u - v - 1 ) ( u - v + 1 ) ( u + v + 1 ) ( u^{2} + u v + 2 u - v + 1 )
\]
in $\bA^3$.

\vspace{4mm}
\noindent \ul{The case $D = 12$:}\; By \Cref{lemma:irred-comps} the map $\hilbirr{12}{2} \to \humbirr{12}{2}$ has degree $2$.
We define $S_{12}$ to be the surface cut out by the equation
\[
  w^2 = ( u v - v^{2} - 1 ) ( u^{2} v - u^{2} - u v + 2 u - v^{2} - 1 )
\]
in $\bA^3$ and define $\widetilde{S}_{12}$ to be the double cover of $S_{12}$ given by
\[
  z^2 = ( u v^{2} + 2 u v + u - 4 v^{2} - 4 ) ( u^{3} + 2 u^{2} v - 6 u^{2} + u v^{2} - 2 u v + 9 u - 4 v^{2} - 4 )
\]
in $S_{12} \times \bA^1$.

\vspace{4mm}
\noindent \ul{The case $D = 13$:}\; By \Cref{lemma:irred-comps} the map $\hilbirr{13}{2} \to \humbirr{13}{2}$ is birational.
Let $\xi_{13}(u,v;w)$ be the polynomial
\begin{align*}
  \xi_{13}(u,v; w) =\,& (u + v + 1) w^3 - (v + 1) (u + v + 1) w^2 \\
  &\hspace{1cm}- (u + v + 1) (uv + u - v) w + u (v + 1) (uv + u + v^2 + 1).
\end{align*}
We define $\widetilde{S}_{13} = S_{13}$ to be the surface cut out by the pair of equations
\[
  \xi_{13}(u,v;w) = 0 \qquad \text{and} \qquad z^2 = \frac{\disc_w \big(\xi_{13}(u,v;w)\big)}{(u + v + 1)^2}
\]
in $\bA^4$, where $\disc_w$ denotes the discriminant with respect to the variable $w$.

\vspace{4mm}
\noindent \ul{The case $D = 17$:}\;  By \Cref{lemma:irred-comps} the map $\hilbirr{17}{2} \to \humbirr{17}{2}$ is birational.
Let $\xi_{17}(u,v;w)$ be the polynomial 
\begin{align*}
  \xi_{17}(u,v;w) =\,& ( u - 1 ) ( u + 2 v + 1 ) w^3 + ( 2 u^{2} + 7 u v - 2 u + 4 v^{2} + v ) w^2  \\
  & \hspace{2cm}- ( u + 2 v - 1 ) ( u v - 2 u + v^{2} ) w - v ( u v - 2 u + v^{2} ).
\end{align*}
We define $\widetilde{S}_{17} = S_{17}$ to be the surface cut out by the pair of equations
\[
  \xi_{17}(u,v;w) = 0 \qquad \text{and} \qquad z^2 = \tfrac{1}{4} \disc_w \big(\xi_{17}(u,v;w)\big)
\]
in $\bA^4$, where $\disc_w$ denotes the discriminant with respect to the variable $w$.

\subsection{The polynomials \texorpdfstring{$f_D(x)$}{fD(x)}}
\label{sec:polynomials-fd}
\hfill

\vspace{4mm}
\noindent \ul{The case $D = 5$:}\;
Identify $\QQ(S_5) \cong \QQ(u,v)$ and define
\[
  f_5(x) = x(x - 1)(x - e_1)(x - e_2)(x - e_3)
\]
where
\begin{align*}
  e_1 =\frac{v(u-1)(u^2+v)}{(u^2-u+v)(uv+u-v)},  &&
  e_2 =\frac{u^2(u-1)(u^2+v)}{(u^2-u+v)(u^3-u+v)},
\end{align*}
\begin{align*}
  e_3 =\frac{(u-1)^2(u-v)(u^2+v)}{u(u^2-u+v)(u^2-uv-u+2v)}.
\end{align*}

\vspace{4mm}
\noindent \ul{The case $D = 8$:}\;
Identify $\QQ(S_8) \cong \QQ(u,v)$ and define 
\[
  f_8(x) = x(x - 1)(x - e_1)(x - e_2)(x - e_3) 
\]
where
\begin{align*}
  e_1 = u^{2}, &&
  e_2 = \frac{ - uv( u - v - 1 )}{  u^{2} + u v + 2 u - v + 1 }, &&
  e_3 = \frac{ - u ( u + 1 )^{2} ( u - v - 1 )}{ v ( u^{2} + u v + 2 u - v + 1 )}.
\end{align*}

\vspace{4mm}
\noindent \ul{The case $D = 12$:}\;
We define 
\[
  f_{12}(x) = x(x - 1)(x - e_1)(x^2 + c_1 x + c_2) 
\]
where
\begin{align*}
  e_1 =\,& \frac{  ( u v - v^{2} - 1 ) ( u^{3} + 2 u^{2} v - 6 u^{2} + u v^{2} - 2 u v + 9 
u - 4 v^{2} - 4 )}{ ( u v^{2} + 2 u v + u - 4 v^{2} - 4 ) ( u^{2} v - u^{2} - u 
        v + 2 u - v^{2} - 1 )},
\intertext{and}
  c_1 =\,& \frac{2 ( u^{3} v + u^{3} + u^{2} v^{3} - 4 u^{2} v^{2} - u^{2} v - 6 u^{2} + u v^{4} + 10 u v^{2} + 9 u - 4  v^{4} - 8 v^{2} - 4 )}{( u v^{2} + 2 u v + u - 4 v^{2} - 4 ) ( u^{2} v - u^{2} - u v + 2 u - v^{2} - 1 )}, \\
  c_2 =\,& \frac{( u - v^{2} - 1 )^{2} ( u^{3} + 2 u^{2} v - 6 u^{2} + u v^{2} - 2 u v + 9 u - 4 v^{2} - 4 )}{( u v^{2} + 2 u v + u - 4 v^{2} - 4 ) ( u^{2} v - u^{2} - u v + 2 u - v^{2} - 1 )^{2}}.
\end{align*}

\vspace{4mm}
\noindent \ul{The case $D = 13$:}\;
We define 
\[
  f_{13}(x) = x(x - 1)(x - e_1)(x - e_2)(x - e_3)
\]
where
\begin{align*}
e_1 &= \frac{v\alpha_1(u+v-1)^2} {(\alpha_1-1)(u+v+1)\bigl(uv+u+v^2+1-2\alpha_1\bigr)},
\\[6pt]
e_2 &= \frac{(\alpha_1+\alpha_3)^2(\alpha_3-1)^2}{(\alpha_1+\alpha_3-1)^2\bigl(uv+u+v^2-\alpha_1^2\bigr)},
\\[6pt]
e_3 &= 1-\frac{\alpha_2(u-v+1)^2}{(\alpha_2-v)(u+v+1)\bigl(uv+u+v^2+1-2v\alpha_2\bigr)},
\end{align*}
and $\alpha_1, \alpha_2, \alpha_3 \in \QQ(S_{13})$ are the three roots of $\xi_{13}(u,v;w)$.

\vspace{4mm}
\noindent \ul{The case $D = 17$:}\;
We define 
\[
  f_{17}(x) = x(x - 1)(c_0 x^3 + c_1 x^2 + c_2 x + c_3)
\]
where
\begin{flalign*}
  c_0 =\,&  u ( u - 1 )^{4} ( u + 2 v + 1 )^{3}, &\\
  c_1 =\,& - ( u - 1 )^{2} ( u + v + 1 ) ( u + 2 v + 1 )^{2} ( u^{3} v^{2} - 2 u^{3} v + 3 u^{3} + 5 u^{2} v^{3} - 4 u^{2} v^{2} + 3 u^{2} v - 6 u^{2} \\
  &+ 8 u v^{4} + 3 u v^{3} - 5 u v^{2} - u v + 3 u + 4 v^{5} + 8 v^{4} + 4 v^{3} ), &\\
  c_2 =\,& ( u + v + 1 )^{2} ( u + 2 v + 1 ) ( 2 u^{5} v^{2} - 4 u^{5} v + 3 u^{5} + 12 u^{4} v^{3} - 16 u^{4} v^{2} + 14 u^{4} v - 12 u^{4} &\\
           &+ 26 u^{3} v^{4} - 16 u^{3} v^{3} + 15 u^{3} v^{2} - 18 u^{3} v + 18 u^{3} + 24 u^{2} v^{5} + 4 u^{2} v^{4} + 4 u^{2} v^{3} &\\
           &+ 10 u^{2} v^{2} + 10 u^{2} v - 12 u^{2} + 8 u v^{6} + 16 u v^{5} + 10 u v^{4} - 8 u v^{3} - 11 u v^{2} - 2 u v + 3 u \\
           &+ 8 v^{6} + 24 v^{5} + 24 v^{4} + 8 v^{3} ), &\\
  c_3 =\,& - ( u + v + 1 )^{3} ( u v - u + v^{2} + 2 v + 1 )^{2} ( u^{3} + 5 u^{2} v - 2 u^{2} + 8 u v^{2} - 5 u v + u + 4 v^{3} ). &
\end{flalign*}

\subsection{Acknowledgements}
\label{sec:ack}
SF was funded by the HYPERFORM consortium, funded by France through Bpifrance.

\subsection{Usage of generative AI}
\label{sec:usage-generative-ai}
Generative AI was used to merge and improve several old \textsc{Magma} scripts of the author for working with cubic and quartic covers of $\bA^2$ and for adapting these routines to the setting of quintic covers and their resolvents (following~\cite{B_HCLIVTPOQR,FV_TBOSCOP1}). 
It also suggested a simplification for the Weierstrass equation $y^2 = f_{13}(x)$ (a full transcript of this may be found in \cite[\texttt{llm-transcript}]{ELECTRONIC}) and was used for copyediting and literature searching.

\bibliographystyle{plain}

\large\bibliography{references}


\end{document}